\documentclass[reqno]{amsart}
\usepackage{amssymb}
\usepackage{mathrsfs}
\usepackage{float}
\usepackage{graphicx}
\usepackage{tabularx}
\usepackage[colorlinks=true,citecolor=blue]{hyperref}
\usepackage[nameinlink,capitalize]{cleveref}
\crefname{enumi}{}{}

\theoremstyle{plain}
\newtheorem{theorem}{Theorem}[section]
\newtheorem{lemma}[theorem]{Lemma}
\newtheorem{proposition}[theorem]{Proposition}
\newtheorem{corollary}[theorem]{Corollary}
\theoremstyle{definition}
\newtheorem{definition}[theorem]{Definition}

\theoremstyle{remark}
\newtheorem{remark}[theorem]{Remark}
\numberwithin{equation}{section}

\let\Im\relax\DeclareMathOperator{\Im}{Im}

\DeclareMathOperator{\Tr}{Tr}
\DeclareMathOperator{\wt}{wt_2}
\DeclareMathOperator{\AC}{AC}

\DeclareMathOperator{\RM}{RM}
\DeclareMathOperator{\ord}{ord}
\DeclareMathOperator{\supp}{supp}
\newcommand{\AND}{\land}
\newcommand{\XOR}{\oplus}

\newcommand{\BF}{\mathbb{F}}
\newcommand{\BQ}{\mathbb{Q}}
\newcommand{\BZ}{\mathbb{Z}}

\newcommand{\CO}{\mathcal{O}}
\newcommand{\CS}{\mathcal{S}}

\newcommand{\simto}{\stackrel{\sim}{\to}}
\newcommand{\ind}{{\mathbf1}}

\usepackage[shortlabels, inline]{enumitem}
\setlist[enumerate,1]{label=\textup{(\arabic*)}}
\SetEnumerateShortLabel{a}{\textup{(\alph*)}}
\SetEnumerateShortLabel{A}{\textup{(\Alph*)}}
\SetEnumerateShortLabel{1}{\textup{(\arabic*)}}
\SetEnumerateShortLabel{i}{\textup{(\roman*)}}
\SetEnumerateShortLabel{I}{\textup{(\Roman*)}}

\title[Classification of Maximal Binomials]{Classification of Binary Binomials with Maximal Bent Components}

\date{\today}

\author{Xianhong Xie$^{1}$}
\address{$^1$School of Artificial Intelligence, Anhui Agricultural University, Hefei 230036, China}
\email{xianhxie@ahau.edu.cn}

\author{Yi Ouyang$^{2,3}$}
\address{$^2$School of Mathematical Sciences, University of Science and Technology of China, Hefei 230026, China}
\address{$^3$Hefei National Laboratory, Universty of Science and Technology of China, Hefei 230088, China}
\email{yiouyang@ustc.edu.cn}

\author{Shenxing Zhang$^{4,5}$}
\address{$^4$School of Mathematics, Hefei University of Technology, Hefei 230601, China}
\address{$^5$State Key Laboratory of Cyberspace Security Defense, Institute of Information Engineering, Chinese Academy of Sciences, Beijing 100085, China}
\email{zhangshenxing@hfut.edu.cn}

\begin{document}

\begin{abstract}
	Let $q=2^m$, $m\ge2$, and $N=q^2-1$. We classify the binomials $F(x)=x^a+x^b$ over $\BF_{q^2}$ having $q^2-q$ bent components. Such a binomial is EA equivalent to $x^{q+1}$ or to $x^{2^i}(x+x^q)$ for some $0\le i<m$. In particular, the exponents $a$ and $b$ each have binary weight at most two.
	The proof uses Walsh divisibility and the first Gauss valuation layer to obtain exact complementary-mask conditions.
	We prove rigidity of the non-bent space, classify all norm endpoints by Fourier identities, classify the masks in every complementary order, and exclude half-block masks by a unique lowest-valuation term.
\end{abstract}

\maketitle

\section{Introduction and statement of results}
\label{sec:introduction}

Set
\[
	m\ge2,\quad
	n=2m,\quad
	q=2^m,\quad
	N=q^2-1,\quad
	k=\BF_q,\quad
	K=\BF_{q^2}.
\]
Every positive exponent is reduced to its unique representative in $\{1,\ldots,N\}$.
This reduction preserves the monomial on $K$, including at zero.
We consider distinct reduced exponents $a,b$, and put
\[
	F(x)=x^a+x^b,\qquad s=\gcd(a,b,N),\qquad h=\gcd(a-b,N).
\]
A component of $F$ is $F_\alpha(x)=\Tr_{K/\BF_2}\bigl(\alpha F(x)\bigr)$.
It is \emph{bent} if every Walsh transform has absolute value $q$.
The maximal possible number of bent components is $q^2-q$ by \cite{PottPasalicMuratovicBajric2018}, and a function attaining this number is called \emph{maximal}.

A systematic study of this extremal property begins with
\cite{PottPasalicMuratovicBajric2018}: no map $E:K\to K$ has more than $q^2-q$ bent components, the norm $x^{q+1}$ and the family $x^{2^i}(x+x^q)$, $0\le i<m$, attain the bound, and the problem of determining all maps attaining it is left open together with questions on the nonlinearity that such a map can reach and on the equivalence relations under which the property is stable.

Later work answered several of these questions without classifying the functions.
In \cite{MesnagerZhangTangZhou2018} the property of having the maximal number of bent components is shown to be invariant under Carlet–Charpin–Zinoviev equivalence (CCZ equivalence), plateaued APN maps are shown not to be maximal, and sufficient conditions are given for trace-type maps.
In \cite{AnbarKalayciMeidlMerai2020} a plateaued map with $q^2-q$ bent components is shown to have nonlinearity at most $2^{n-1}-2^{\lfloor (n+m)/2\rfloor}$, the class $x^{2^r}\Tr_{K/k}\bigl(\Lambda(x)\bigr)$, with $\Lambda$ a linearized permutation, is analysed, and many pairwise extended affine (EA) inequivalence maximal maps are exhibited for even $m$.
In \cite{XieOuyang2023} maximal maps are constructed from the Niho and Maiorana--McFarland classes, and the binomial $x^{2^m+1}+x^{2^i+1}$ is proved to be maximal exactly for $i=0$.

The monomial case is settled: $x^d$ is maximal if and only if
$d\equiv 2^j(q+1)\pmod N$ \cite{HuWangXieLuo2021}.
For binomials the situation is different.
Bentness of a binomial Boolean function is reduced to Gauss sums, and for an extension degree four times an odd number conjecturally to a Kloosterman sum \cite{Flori2016}; the known infinite families, in particular the Niho binomials of Dobbertin et al.~\cite{HellesethKholoshaMesnager2012}, are described for exponents of Niho or Dillon type, that is, under arithmetic restrictions on $a$ and $b$.
No classification of binomials was available when $a$ and $b$ range over all of $\{1,\dots,N\}$, and the vectorial case, where a map is measured by the number of its bent components rather than by its own nonlinearity, had not
been treated at all.

A complete answer remained out of reach even after \cite{XieOuyang2023}.
For a general exponent pair, computations with Magma reported in \cite{XieOuyang2023} suggest that every maximal binomial is EA equivalent either to the norm $x^{q+1}$ or to $x^{2^{i}}(x+x^{q})$, but no proof of this assertion was known.
Recent work has made partial progress under extra arithmetic hypotheses, it is proved in \cite{XieOuyang2026} that every maximal binomial is EA equivalent to one of the two families above.

The present paper supplies that classification.
We determine every coefficient-one binomial with $q^2-q$ bent components under the hypothesis $a\not\equiv b\pmod N$, and obtain exactly the two families displayed in \cref{thm:main-classification}.
The proof is spectral and arithmetic rather than constructive: Walsh divisibility forces the complementary mask, the first Gauss valuation layer yields the exact complementary-mask conditions, and Stickelberger's theorem in the form used in \cite{GologluMcGuireMoloney2011} supplies the arithmetic obstruction.
In particular no evaluation of Kloosterman sums, on which the Boolean binomial literature relies, is needed.

\begin{theorem}
	\label{thm:main-classification}
	The binomial $F$ is maximal if and only if
	\begin{enumerate}[1]
		\item $\{a,b\}\equiv \{2^i,2^j(q+1)\}\pmod N$ for some $0
		\le i,j\le n-1$; or,
		\item $\{a,b\}\equiv \{2^i+2^j,2^i+2^{j+m}\}\pmod N$ for some $0\le i,j\le n-1$, where $i-j\not\equiv 0,m\pmod n$.
	\end{enumerate}
	Equivalently, $F$ is  EA equivalent to
	\[
		x^{q+1}\quad\text{or}\quad
		x^{2^i}(x+x^q)\quad\text{for some }0\le i<m.
	\]
\end{theorem}

\begin{proof}
	We give a proof sketch, details are found in the subsequent sections.
	If $s>1$, then $h=q-1$ by \cref{lem:common-factor-reduction}, and \cref{thm:full-difference} applies. If $s=1$, then $h\mid q-1$ by \cref{lem:mask-arithmetic}. We distinguish three cases: $h=1$ (\cref{thm:unit-difference}), $h=q-1$ (\cref{thm:full-difference}) and $1<h<q-1$ (the proper coprime branch, treated in \cref{sec:proper-coprime-endpoint} and \cref{sec:proper-coprime-nonendpoint}).  In the latter case, there exists a unique submask $0\leq j\leq q-1$ of $q-1$ satisfying
	\[
		(a-b) j+b(q-1)\equiv 0\pmod N.
	\]
	The endpoint case $j=0,q-1$ is treated in \cref{sec:proper-coprime-endpoint} and proved in \cref{thm:all-endpoint}.
	
	The nonendpoint case $j\ne0,q-1$ is treated in \cref{sec:proper-coprime-nonendpoint}, which is impossible by \cref{thm:all-nonendpoint}. Hence, in all cases $F$ is EA equivalent to $x^{q+1}$ or $x^{2^i}(x+x^q)$.
	
	For sufficiency, Pott et al. \cite{PottPasalicMuratovicBajric2018} prove maximality of each displayed representative.
	An EA transformation has the form	$G(x)=A(F(Bx+b))+L(x)+c$, with $A,B$ invertible binary linear maps	and $L$ binary linear, and the number of bent	components is EA invariant. The case $(1)$ is EA equivalent to $x^{q+1}$ by taking $B(x)=x^{2^{m-j}}$, $A(x)=x$, $L(x)=x^{2^{m+i-j}}$ and $b=c=0$. The case $(2)$ is EA equivalent to $x^{2^i}(x+x^q)$ by taking $B(x)=x^{2^{m-j}}$, $L(x)=0$ ,$b=c=0$ and $A(x)=x\ (i<j)$ or $=x^{q}\ (i>j)$.
\end{proof}

The proof is an exhaustive arithmetic partition rather than a search over exponents.
Maximality forces $h\mid q-1$, if $s>1$, then $h=q-1$, and the coprime case $s=1$ splits into $h=1$, $h=q-1$, and $1<h<q-1$.
In the proper coprime case $s=1$ with $1<h<q-1$, the non-bent space is the subfield $k$, the full-mask condition leaves only endpoints or half-blocks for every complementary divisor $R=(q-1)/h$, including the value $R=3$, and the half-block contradiction together with endpoint rigidity closes the argument.
Since $h\mid q-1$ throughout, these alternatives exhaust the possible arithmetic types and complete the proof of \cref{thm:main-classification}, no separate treatment of individual exponents is required.

\cref{sec:preliminaries} establishes the spectral foundations and the derivative distributions, and \cref{sec:gauss} turns Walsh divisibility into the complementary mask.
\cref{sec:endpoints} settles $s>1$, $h=1$, and $h=q-1$.
In the proper coprime branch \cref{sec:proper-coprime-endpoint} determines the endpoint masks by rigidity of the non-bent space and Fourier identities, while \cref{sec:proper-coprime-nonendpoint} excludes every remaining mask, the half-block case included, by a unique lowest-valuation term.
Only the monomial theorem of \cite{HuWangXieLuo2021} is quoted from outside, no classification of binomials is assumed.

\section{Preliminaries and spectral divisibility}\label{sec:preliminaries}

\subsection{Conventions and standard facts}

The following notations will be used throughout this article.
In the sequel, unless otherwise specified, all variables denoting field elements are taken in $K$.
Let
\[
	\Tr=\Tr_{K/\BF_2}\qquad\text{and}\qquad
	\Tr'=\Tr_{k/\BF_2}\qquad\text{and}\qquad
	\psi(x)=(-1)^{\Tr(x)}.
\]
For a map $E$ defined on $K$, denote the \emph{derivative}
\[
	D_tE(x)=E(x+t)+E(x).
\]
For a Boolean function $f$ on $K$, define the Walsh transform and autocorrelation
\[
	W_f(z)=\sum_{x}(-1)^{f(x)+\Tr(zx)},\qquad
	\AC_f(t)=\sum_{x}(-1)^{D_t f(x)}.
\]

For a map $E:K\to K$, its \emph{component} indexed by $\alpha\in K$ is
\[
	E_\alpha(x)=\Tr\bigl(\alpha E(x)\bigr),
\]
and denote $W_{E,\alpha}(z):=W_{E_\alpha}(z)=\sum_{x}\psi\bigl(\alpha E(x)+zx\bigr)$.
A component $E_\alpha$ is \emph{bent} if $|W_{E,\alpha}(z)|=q$ for all $z$.
Denote
\[
	S_E=\{\alpha: E_{\alpha}\ \text{is not bent}\}.
\]
When $E$ is maximal, we will show that $S_E$ is a binary space and denote by
\[
	S_E^\perp=\{y\in K:\Tr(xy)=0,\forall x\in S_E\}
\]
its orthogonal complement with respect to $(x,y)\mapsto\Tr(xy)$.
If $E$ is a polynomial, then $S_E$ is invariant under binary Frobenius since $W_{E,\alpha^2}(z^2)=W_{E,\alpha}(z)$.

Denote by $[X^\ell]f$ the coefficient of $X^\ell$ in a polynomial $f(X)$.
The polynomial
\[
	P_U(X)=\prod_{w\in U}(X+w)\in K[X]
\]
of a binary subspace $U$ is its monic linearized subspace polynomial.
Since $P_U$ has distinct roots, $P'_U(X)=[X]P_U\ne0$.
If $U$ is invariant under binary Frobenius $x\mapsto x^2$, then $P_U(X)\in\BF_2[X]$ and $[X]P_U=1$.
If $U$ is linear over $\BF_{2^r}$, then $P_U(X)$ is a linearized polynomial of $X^{2^r}$.

Define
\[
	B_U(X)=\ind_{K\setminus U}.
\]
If $U$ is invariant under binary Frobenius, then
\[
	B_U(X)=1+\prod_{\alpha\notin U}(X+\alpha)=1+\frac{X^{q^2}+X}{P_U(X)}\in K[X]
\]
since $\prod_{\alpha\notin U} (u+\alpha)=\prod_{\alpha\notin U}\alpha=[X]P_U=1$ for $u\in U$.

Positive exponents of polynomial functions on $K$ are reduced to $\{1,\ldots,N\}$.
In multiplicative character indices, $(u)_N$ means the least nonnegative residue in $\{0,\ldots,N-1\}$; when such a residue is used as a positive function exponent, zero is replaced by $N$.
The notation $\wt(u)$ denotes binary Hamming weight.
For nonnegative integers $j,\ell$, $j\preceq\ell$ means that the binary support of $j$ is contained in that of $\ell$.
The symbols $\AND$ and $\XOR$ denote bit-wise AND and XOR, respectively.

\begin{definition}
	Two vectorial maps are \emph{EA equivalent} if $E=A\circ G\circ B+C$, where $A,B$ are affine permutations of the output and input spaces, respectively, and $C$ is affine.
\end{definition}

EA equivalence preserves the number of bent components and preserves algebraic degree for maps of degree at least two.
For a reduced univariate polynomial, its \emph{vectorial algebraic degree} is the largest binary weight among its nonzero exponents.

We use the following standard results, stating their scope explicitly.
\begin{itemize}
	\item \cite{PottPasalicMuratovicBajric2018}: $\#S_E\ge q$ for every $E:K\to K$.
	\item \cite{Carlet2021}: A bent Boolean function in $2m\ge4$ variables has degree at most $m$.
	\item \cite{MacWilliamsSloane1977}: A nonzero word of Reed--Muller code $\RM(d,r)$, i.e., a nonzero degree-at-most-$d$ Boolean function in $r$ variables, has weight at least $2^{r-d}$.
	Equality characterizes the indicator of an affine flat of codimension $d$.
	In the range used here, $d\ge2$ and $r-d\ge2$, there is no weight strictly between $2^{r-d}$ and $3\cdot2^{r-d-1}$.
	\item \cite{HuWangXieLuo2021}: The monomial classification states that $x^d$ is maximal precisely when $d\equiv2^j(q+1)\pmod N$ for some $j$.
\end{itemize}

\subsection{Walsh divisibility, the non-bent space, and derivative distributions}

\begin{lemma}
	\label[lemma]{lem:2-valuation-Walsh}
	If $E:K\to K$ is maximal, then $S_E$ is a binary $m$-space and $q\mid W_{E,\alpha}(z)$.
	Moreover, $W_{E,\alpha}(z)/q\equiv B_{S_E}(\alpha)\pmod 2$.
\end{lemma}

\begin{proof}
	Fix an isomorphism $K\simto \BF_2^n$, which gives a binary coordinate for each element in $K$.
	Then the Walsh transform can be written as
	\[
		W_{E,\alpha}(z)=\sum_{x\in\BF_2^n}(-1)^{z\cdot x}
			\prod_{i=1}^{n}\bigl(1-2\alpha_i E_i(x)\bigr).
	\]
	If we view it as a multilinear integer polynomial on $\alpha_i$'s, its coefficient of degree $d$ is divisible by $2^d$.
	If $2^c$ divides every value $W_{E,\alpha}(z)$, then the Boolean function $W_{E,\alpha}(z)/2^c\bmod2$ has degree at most $c$.
	For $c<m$, this Boolean function vanishes outside $S_E$, because all bent Walsh values are $\pm q$.
	Its support has size at most $\#S_E=q$, which is less than the minimal weight $2^{n-c}$ of $\RM(c,n)$ because $c<m$ implies $2^{n-c}>2^{n-m}=q$.
	It must vanish identically and then $2^{c+1}$ divides every value $W_{E,\alpha}(z)$.
	Starting at $c=0$ and inducting proves divisibility by $q$.

	Now $B(\alpha):=W_{E,\alpha}(z)/q \bmod2$ has degree at most $m$ and equals one outside $S_E$.
	Note that $B(0)=0$ because $W_{E,0}(z)=0$ or $q^2$.
	Hence $1+B$ is supported in $S_E$, so its weight is at most $\#S_E=q$.
	Since $1+B\in\RM(m,n)$ is nonzero and the minimum weight of $\RM(m,n)$ is $2^{n-m}=q$, its weight is exactly $q$ and its support is $S_E$.
	The equality characterization forces $1+B=\ind_{S_E}$ and $S_E$ is an affine $m$-flat.
	Since $0\in S_E$, it is a binary $m$-space.
	Finally, $\alpha\in S_E$ if and only if $B(\alpha)=0$, if and only if $2q\mid W_{E,\alpha}(z)$.
\end{proof}

\begin{lemma}
	\label[lemma]{lem:preimage-size-E}
	Let $E:K\to K$ be maximal.
	Then for $t\ne0$,
	\[
		d_{E,t}(y):=\#(D_tE)^{-1}(y)
	\]
	is constant on the additive cosets of $S_E^\perp$.

	If $W_{E,\alpha}(0)=q$ for all $\alpha\notin S_E$, then $n_E(y)-q\ind_{\{0\}}(y)$ is constant on the additive cosets of $S_E^\perp$, where
	\[
		n_E(y):=\#E^{-1}(y).
	\]
\end{lemma}

\begin{proof}
	Since $W_{E,\alpha}(z)^2=q^2$ for all $\alpha\notin S_E$ and $\sum_{z}(-1)^{\Tr(zt)}=0$,
	\begin{align*}
		d_{E,t}(y)&
		=\frac1{q^4}\sum_{x_1,x_2,\alpha,z} \psi\bigl(\alpha(E(x_1)+E(x_2)+y)+z(x_1+x_2+t)\bigr)\\&
		=\frac1{q^4}\sum_{\alpha,z} W_{E,\alpha}(z)^2\psi(\alpha y+zt)
		=\frac1{q^4}\sum_z\psi(zt)\sum_{\alpha\in S_E} W_{E,\alpha}(z)^2\psi(\alpha y)
	\end{align*}
	is unchanged by $y\mapsto y+v$ for any $v\in S_E^\perp$.

	If $W_{E,\alpha}(0)=q$ for all $\alpha\notin S_E$, then
	\begin{align*}
		n_E(y)-q\ind_{\{0\}}(y)&
		=\frac1{q^2}\sum_{\alpha,x}\psi\bigl(\alpha E(x)+\alpha y\bigr)-\frac1q\sum_{\alpha}\psi(\alpha y)\\&
		=\frac1{q^2}\sum_{\alpha\in S_E}\Bigl(W_{E,\alpha}(0)-q\Bigr)\psi(\alpha y)
	\end{align*}
	is unchanged by $y\mapsto y+v$ for any $v\in S_E^\perp$.
\end{proof}

\section{Gauss-sum coefficient constraints and the mask}
\label{sec:gauss}

Let $\CO$ be the ring of integers of the unramified extension of $\BQ_2$ of degree $n$.
Then $\CO/2\CO\cong K$.
Let $\nu_2$ be the normalized valuation of $\CO$.
Let $\omega:K^*\to\CO^\times$ be the Teichm\"uller character and set
\[
	G(j):=\sum_{x\in K^*}\omega(x)^{-j}\psi(x),
 \qquad 0\le j<N,
\]
the Gauss sum of the character $\omega^{-j}$.
Then $G(0)=-1$, $\nu_2\bigl(G(r)\bigr)=\wt(r)$ for $0\le r<N$ by Stickelberger's congruence theorem, and the Fourier inverse transform gives
\[
	\psi(u)=\frac1N\sum_{j=0}^{N-1}G(j)\omega(u)^j.
\]

For $0\le \ell,t<N$, let
\[
	C_{\ell,t}:=\frac1{N^2}\sum_{\alpha,z\in K^*}
	W_{F,\alpha}(z)\omega(\alpha)^{-\ell}\omega(z)^{-t}
\]
denote the Fourier coefficient of $W_{F,\alpha}(z)$ at $\omega(\alpha)^\ell\omega(z)^t$.
Denote
\[
	\CS_{\ell,t}:=\{(j,i)\in\{0,\ldots,N-1\}^2: j+i\equiv\ell,\ aj+bi+t\equiv0\pmod N\}
\]
and
\[
	A_{\ell,t}:=\{j\preceq\ell:aj+b(\ell-j)+t\equiv0\pmod N\}=\{j\preceq\ell:(j,i)\in\CS_{\ell,t}\ \text{for some}\ i\}.
\]

\begin{theorem}\label{thm:v2C}
	If $F$ is maximal, then for $0\le\ell,t<N$, $q\mid C_{\ell,t}$ and
	\[
		C_{\ell,t}/q\equiv \begin{cases}
			0,&t\ne0,\\
			[X^\ell]B_{S_F},&t=0,\ \ell\ne0
		\end{cases}\pmod2.
	\]
	Moreover,
	\begin{enumerate}
		\item if $\wt(\ell)+\wt(t)=m$, then $\#A_{\ell,t}\equiv C_{\ell,t}/q\pmod 2$;
		\item if $\CS_{\ell,t}=\{(j,i)\}$, then $\nu_2\bigl(C_{\ell,t}\bigr)=\wt(j)+\wt(i)+\wt(t)$.
		\item if $\#A_{\ell,t}=1$, then $\nu_2(C_{\ell,t})=\wt(\ell)+\wt(t)$.
	\end{enumerate}
\end{theorem}

\begin{proof}
	By \cref{lem:2-valuation-Walsh}, $q\mid C_{\ell,t}$.
	Note that $N=\#K^*$ is odd.
	If $t\ne 0$, then
	\[
		\frac{C_{\ell,t}}q\equiv \sum_{\alpha,z\in K^*}
		B_{S_F}(\alpha)\omega(\alpha)^{-\ell}\omega(z)^{-t}
		=\sum_{\alpha\in K\setminus S_F}\omega(\alpha)^{-\ell}\sum_{z\in K^*}\omega(z)^{-t}=0\pmod 2.
	\]
	If $t=0$, then
	\[
		\frac{C_{\ell,0}}q
		\equiv\sum_{\alpha\in K^*}B_{S_F}(\alpha)\omega(\alpha)^{-\ell}
		\equiv\sum_{\alpha\in K^*}B_{S_F}(\alpha)\alpha^{-\ell}
		\equiv[X^\ell]B_{S_F} \pmod 2.
	\]
	
	For nonzero $\alpha$ and $z$, we have
	\begin{align*}
		W_{F,\alpha}(z)&
		=1+\sum_{x\in K^*}\psi\bigl(\alpha(x^a+x^b)+zx\bigr)\\&
		=1+\frac{1}{N^3}\sum_{x\in K^*}\sum_{j,i,l=0}^{N-1}
		G(j)G(i)G(l)\omega^j(\alpha x^a)\omega^i(\alpha x^b)\omega^{l}(zx)\\&
		=1+\frac{1}{N^3}\sum_{j,i,l=0}^{N-1} G(j)G(i)G(l) \omega^{j+i}(\alpha) \omega^{l}(z) \sum_{x\in K^*} \omega^{aj+bi+l}(x)\\&
		=1+\frac{1}{N^2}\sum_{j,i=0}^{N-1} G(j)G(i)G\bigl((-aj-bi)_N\bigr)\omega^{j+i}(\alpha) \omega^{-aj-bi}(z)
	\end{align*}
	by the Fourier inverse transform.
	Then for $(\ell,t)\ne(0,0)$,
	\begin{equation}\label{eq:C-ell-t-expansion}
		C_{\ell,t}=\frac{G(t)}{N^2}\sum_{(j,i)\in\CS_{\ell,t}}G(j)G(i),
	\end{equation}
	where
	\[
		\CS_{\ell,t}:=\{(j,i)\in\{0,\ldots,N-1\}^2: j+i\equiv\ell,\ aj+bi+t\equiv0\pmod N\}.
	\]

	For representatives $0\le j,i,\ell<N$ satisfying $j+i\equiv\ell\pmod N$, it's well known that $\wt(j)+\wt(i)\ge\wt(\ell)$.
	The equality holds precisely when $j\preceq\ell$ and $i=\ell-j$.
	If $\wt(\ell)+\wt(t)=m$, then
	\[
		\nu_2\bigl(G(t)G(j)G(i)\bigr)
		=\wt(t)+\wt(j)+\wt(i)\ge \wt(t)+\wt(\ell)=m.
	\]
	Hence
	\[
		\#A_{\ell,t}
		\equiv \#\{(j,i)\in\CS_{\ell,t}:\wt(j)+\wt(i)=\wt(\ell)\}
		\equiv \frac{C_{\ell,t}}q\pmod2
	\]
	by \cref{eq:C-ell-t-expansion} since $N$ is odd.
	If $\CS_{\ell,t}=\{(j,i)\}$, then $G(j)G(i)$ is the unique term with minimal $2$-adic valuation in the summation \cref{eq:C-ell-t-expansion}, and the second assertion follows.
	If $A_{\ell,t}=\{j\}$, then $(j,\ell-j)$ is the unique pair in $\CS_{\ell,t}$ with minimal $\wt(j)+\wt(i)$.
	The result then follows by $\wt(j)+\wt(i)=\wt(\ell)$ since $j\preceq \ell$.
\end{proof}

\begin{lemma}
	\label[lemma]{lem:mask-arithmetic}
	If $F$ is maximal, then $F^{-1}(0)=\mu_h\cup\{0\}$ has size $h+1$, and $A_{q-1,0}\ne\emptyset$, i.e., there is $0\le j\le q-1$ such that
	\[
		(a-b)j+b(q-1)\equiv0\pmod N.
	\]
	In particular, $h\mid b(q-1)$.
	Moreover,
	\begin{enumerate}
		\item if $s=1$, then $h\mid q-1$;
		\item if $s=1$ and $1<h<q-1$, then $A_{q-1,0}=\{j\}=\{RJ\}$ for some $0\le J\le h$, and $\#A_{\ell,t}\le1$ for all $t$ and all $\ell<(q+1)R$.
	\end{enumerate}
	Here $R=(q-1)/h$.
\end{lemma}

\begin{proof}
	For $x\ne0$, $F(x)=0\iff x^{a-b}=1\iff x\in \mu_h$.
	Thus $\#F^{-1}(0)=h+1$.
	Note that
	\[
		\frac1{P_{S_F}(X)}=\sum_{\alpha\in S_F}\frac1{X+\alpha}
		=\sum_{i\ge0}\Bigl(\sum_{\alpha\in S_F}\alpha^i\Bigr)X^{-i-1}.
	\]
	Since $[X]P_{S_F}=1$, comparison with the leading term $X^{-q}$ proves $\sum_{\alpha\in S_F}\alpha^{q-1}=1$.
	Hence
	\[
		[X^{q-1}]B_{S_F}(X)
		=[X^{q-1}]\frac{X^{q^2}+X}{P_{S_F}(X)}
		=\sum_{\alpha\in S_F}\alpha^{q^2-q}
		=\Bigl(\sum_{\alpha\in S_F}\alpha^{q-1}\Bigr)^q=1.
	\]
	By \cref{thm:v2C}, $\#A_{q-1,0}$ is odd and thus $A_{q-1,0}\ne\emptyset$.
	Reducing the congruence equality modulo $h$ proves $h\mid b(q-1)$.

	Clearly, $\gcd(h,b)\mid s$.
	If $s=1$, then $\gcd(h,b)=1$ and $h\mid q-1$.
	Set $M=N/h=(q+1)R$.
	If $1<h<q-1$, then
	\[
		\frac{a-b}{h}\,j+bR\equiv0\pmod M,
		\qquad \gcd\Bigl(\frac{a-b}{h},M\Bigr)=1.
	\]
	Since $M>q-1$, at most one solution lies in $[0,q-1]$.
	Clearly, $R\mid j$.
	If $\ell<(q+1)R$, then any
	two solutions of $(a-b)j+b\ell+t\equiv0\pmod N$ have first coordinates congruent modulo $M$.
	Every submask solution has $0\le j\le \ell<M$, so there is at most one.
\end{proof}

\section{Boundary cases for \texorpdfstring{$h$}{h} and the common-factor case}
\label{sec:endpoints}

In this section, we will treat the extreme cases $h=1$ and $q-1$, as well as the common-factor case $s>1$.

\subsection{The common-factor case}

\begin{lemma}
	\label[lemma]{lem:common-factor-reduction}
	If $s>1$, then $s\mid q-1$ and $h=q-1$.
\end{lemma}

\begin{proof}
	Since $\Tr\bigl(F(x)\bigr)$ is constant on each $(K^*)^{N/s}$-coset in $K^*$ with order $s$, it follows that $W_{F,\alpha}(0)\equiv1\pmod s$.
	Since $W_{F,\alpha}(0)=\pm q$ and $s>1$, both signs cannot occur.
	Hence either $s\mid q-1$ and every bent sign is positive, or $s\mid q+1$ and every bent sign is negative.

	Since $\#F^{-1}(0)=h+1$ by \cref{lem:mask-arithmetic}, we have
	\[
		\sum_{\alpha} W_{F,\alpha}(0)
		=\sum_{\alpha,x} \psi\bigl(\alpha F(x)\bigr)
		=q^2\#F^{-1}(0)=q^2(h+1).
	\]
	In the negative case, $W_{F,\alpha}(0)\le q^2$ and then
	\[
		q^3\ge \sum_{\alpha\in S_F}W_{F,\alpha}(0)
		=q^2(h+1)+q(q^2-q)
		=q^2h+q^3>q^3,
	\]
	a contradiction.
	In the positive case,
	\[
		\sum_{\alpha\in S_F}W_{F,\alpha}(0)
		=q^2(h+1)-q(q^2-q)
		=q\#\{x:F(x)\in S_F^\perp\}>0.
	\]
	Therefore $h\ge q-1$.
	If $g=\gcd(a-b,q+1)$, then $g\mid h\mid b(q-1)$ by \cref{lem:mask-arithmetic}.
	Thus $g\mid b$, so $g\mid a$ and $g\mid s\mid q-1$.
	Hence $g=1$, $h\mid q-1$ and then $h=q-1$.
\end{proof}

\begin{lemma}
	\label[lemma]{lem:common-factor-S-F}
	If $F$ is maximal and $s>1$, then $S_F=S_F^\perp=k$.
\end{lemma}

\begin{proof}
	By \cref{lem:common-factor-reduction}, $s\mid q-1$ and $h=q-1$.
	By \cref{lem:mask-arithmetic}, $F^{-1}(0)=\mu_{q-1}\cup\{0\}=k$.
	Since $a\equiv b\pmod{q-1}$, one has $\gcd(a,q-1)=s$ and then $H:=(k^*)^a$ has order $e:=(q-1)/s$.
	Write $\BF_2(H)=\BF_{2^r}$.
	
	By \cref{lem:preimage-size-E},
	\[
		\#F^{-1}(y+v)-q\ind_{y+v=0}=\#F^{-1}(y)-q\ind_{y=0}
	\]
	for $v\in S_F^\perp$.
	Taking $y=0$ gives $\#F^{-1}(v)=0$ for nonzero $v\in S_F^\perp$, while $\#F^{-1}$ is constant on every other $S_F^\perp$-coset.
	Since each size is a multiple of $s$, at most $e=(q^2-q)/(qs)$ such cosets are occupied.

	Since $F(\lambda x)=\lambda^aF(x)$ for $\lambda\in k^*$, the spaces $S_F$ and $S_F^\perp$ are invariant under $H$, hence linear over $\BF_{2^r}$.
	If $(c-1)y\in S_F^\perp$ with $c\in H\setminus\{1\}$, then $y\in S_F^\perp$ since $c-1$ is invertible in $\BF_{2^r}$.
	Therefore, the action of $H$ on the nonzero cosets of $K/S_F^\perp$ is free.
	Since $\#H=e$, the number of occupied nonzero cosets is exactly $e$ and all their fibers have size $s$.

	Set $J=P_{S_F^\perp}\circ F$.
	Since $P_{S_F^\perp}(cX)=cP_{S_F^\perp}(X)$ for $c\in H$, the nonzero image of $J$ is an orbit $wH$.
	Frobenius invariance gives $(wH)^2=wH$, whence $w\in H$, so $\Im J=H\cup\{0\}$.
	Since $F^{-1}(x)=k$ and $\#F^{-1}(v)=0$ for nonzero $v\in S_F^\perp$,
	\[
		J(X)^e=\ind_{K\setminus k}(X)\equiv \sum_{i=1}^q X^{i(q-1)}\pmod{X^{q^2}-X}.
	\]
	Since the degree of $P_{S_F^\perp}$ is $\#S_F^\perp=2^m$ and only exponents $2^i$ with $r\mid i$ can occur in $P_{S_F^\perp}$, the polynomial $P_{S_F^\perp}$ (resp. $J$, $J^e$) has at most $d+1$ (resp. $2(d+1)$, $[2(d+1)]^{\wt(e)}$) monomials, where $d=m/r$.
	Therefore, $q=2^{dr}\le[2(d+1)]^{\wt(e)}\le[2(d+1)]^r$ and then $d\le3$.

	Since $S_F$ is $\BF_{2^r}$-linear, it is the $2^r$-linearized associate of a monic polynomial $f(T)\in\BF_2[T]$ of degree $d$.
	Since $f(T)\mid T^{2d}-1$, it is easy to see that $f(T)=T^d-1$ by $d\le 3$.
	Hence $P_{S_F}=X^q+X$ and $S_F=S_F^\perp=k$.
\end{proof}

\subsection{The unit-difference case}

In this section, we consider the case $h=1$.

\begin{lemma}
	\label[lemma]{lem:power-image}
	If $x^d$ permutes $K$ and $\#\Im D_1 x^d\le q/2$, then $x^d$ is binary linear.
\end{lemma}

\begin{proof}
	Put $f(x)=x^d$, $A=\Im D_1 f$, $\xi=\#(D_1 f)^{-1}(1)$, and $\theta=\xi/q^2$.
	If $D_1 f(x)\ne 1$, then $x\ne0$, and
	\[
		D_1 f\Bigl(\frac{1}{x}\Bigr)+1=\frac{D_1 f(x)+1}{x^d}\ne 0.
	\]
	Since $f$ permutes $K$, the pair $\bigl(D_1 f(x),D_1 f(1/x)\bigr)\in (A\setminus\{1\})^2$ determines $x$ uniquely.
	Therefore,
	\[
		q^2-\xi \le (\#A-1)^2<(\#A)^2\le q^2/4
	\]
	and $\theta>3/4$.
	For $u\ne0$, let $g_u(x)=\Tr\bigl(u f(x)\bigr)$ and
	\[
		c_u(v)=\frac1{q^2}\sum_{x}\psi\bigl(uf(x)+vx\bigr)
		=\frac1{q^2}\sum_{x}(-1)^{g_u(x)+\Tr(vx)}.
	\]
	For $u,u'\ne0$, choose $\lambda$ with $\lambda^d=u'/u$.
	Then $u'f(x)=uf(\lambda x)$.
	This implies that
	\[
		T_u:=\sum_{v} c_u(v)^3
		=\frac1{q^4}\sum_{x,y}\psi\bigl(u(f(x)+f(y)+f(x+y))\bigr).
	\]
	is independent of $u\ne0$.
	Since there are $q^2+(q^2-1)\xi$ pairs $(x,y)$ with $f(x)+f(y)+f(x+y)=0$, we have
	\[
		\sum_{u} T_u=1+(q^2-1)T_1
		=\frac{q^2+(q^2-1)\xi}{q^2}
	\]
	and then $T_u=T_1=\theta$ for any $u\ne 0$.

	Fix $u$.
	Since $\sum_{v} c_u(v)^2=1$ by the Parseval identity, it follows that
	\[
		M_u:=\max_v c_u(v)\ge \sum_v c_u(v)^3=T_u=\theta>\frac{3}{4}.
	\]
	Denote $L_u(x)=\Tr(vx)$ where $c_u(v)=M_u$.
	Set $L_0=0$.
	The relative distance between $L_u$ and $g_u$ is
	\[
		\frac{1-c_u(v)}{2}\le \frac{1-\theta}{2}<\frac{1}{8}.
	\]
	For every $u,v$, the relative distance between $L_u+L_v+L_{u+v}$ and $g_u+g_v+g_{u+v}$ is at most $3/8<1/2$.
	Since $g_u+g_v+g_{u+v}=0$, one has $L_u+L_v+L_{u+v}=0$, and then $u\mapsto L_u$ is binary linear.
	For fixed $x$, the nondegeneracy of the trace pairing gives a unique $A_0(x)\in K$ such that $L_u(x)=\Tr\bigl(uA_0(x)\bigr)$ for all $u$.
	Since each $L_u$ is binary linear in $x$, this same nondegeneracy proves that $A_0$ is binary linear.

	Denote $S:=\{x:f(x)=A_0(x)\}$.
	Then
	\[
		\#S=q^{-2}\sum_{x,u} \psi\bigl(u(f(x)-A_0(x))\bigr)
		=1+\sum_{u\ne0}M_u\ge 1+\frac{3}{4}(q^2-1)
		>\frac{3}{4}q^2.
	\]
	For each $t\ne0$, the functions $A_0(tx)$ and $t^d A_0(x)$ are binary linear and agree on $S\cap t^{-1}S$.
	Since
	\[
		\#(S\cap t^{-1}S)\ge \#S+\#t^{-1}S-q^2>\frac{q^2}2,
	\]
	it follows that $A_0(tx)=t^d A_0(x)$ for all $x$.
	For any nonzero $t\in S$, the relation $f(t)=A_0(t)=t^dA_0(1)$ gives $A_0(1)=1$.
	Hence $f=A_0$ is binary linear.
\end{proof}

\begin{theorem}\label{thm:unit-difference}
	If $F$ is maximal and $h=1$, $F$ is EA equivalent to $x^{q+1}$.
\end{theorem}

\begin{proof}
For the map $T(x)=(x^a,x^b)$, define its Walsh transform at $(\alpha,\beta,z)$ by
	\[
		W_{\alpha,\beta}(z)=\sum_{x} \psi(\alpha x^a+\beta x^b+zx).
	\]
	When $\alpha,\beta,z$ are all nonzero, since $h=1$, the congruence equation
	\[
		j+i\equiv \ell,\qquad aj+bi+t\equiv 0\pmod N
	\]
	has a unique solution $(j,i)$ modulo $N$.
	For $(\ell,t)\ne(0,0)$,
	\[
		\nu_2(C_{\ell,t})=\wt(j)+\wt(i)+\wt(t)\ge m
	\]
	by \cref{thm:v2C}, which implies that $q$ divides
	\[
		W_{\alpha,\beta}(z)
		=1-\frac{1}{N^2}+\frac{1}{N^2}\sum_{(j,i)\ne(0,0)}^{N-1}G(j)G(i)G\bigl((-aj-bi)_N\bigr)\omega^{j}(\alpha)\omega^{i}(\beta) \omega^{-aj-bi}(z).
	\]
	Similarly, $q\mid W_{\alpha,\beta}(0)$ since $q\mid C_{\ell,0}$; $q\mid W_{0,\beta}(z)$ since $q\mid C_{i,-bi}$; $q\mid W_{\alpha,0}(z)$ since $q\mid C_{j,-aj}$.

	Regard $(\alpha,\beta)$ as $2n$ binary coordinates and write $E_a(x)=x^a$, $E_b(x)=x^b$.
	Then, similarly to the proof of \cref{lem:2-valuation-Walsh},
	\[
		W_{\alpha,\beta}(z)=\sum_{x\in\BF_2^n}(-1)^{z\cdot x}\prod_{i=1}^n \bigl(1-2\alpha_i E_{a,i}(x)\bigr)\bigl(1-2\beta_i E_{b,i}(x)\bigr)
	\]
	and then the Boolean function $p_z(\alpha,\beta):=W_{\alpha,\beta}(z)/q \bmod2$ has degree at most $m$.
	Since $(-1)^{z\cdot x}$ is odd, the degree-$m$ terms of $p_z$ are independent of $z$.
	Hence $\deg(p_z+p_0)\le m-1$.

	For nonzero $\alpha$ and $\beta$, there is a unique $(\gamma,\lambda)\in(K^*)^2$ such that $(\alpha,\beta)=(\gamma\lambda^a,\gamma\lambda^b)$ since $h=1$.
	Thus $W_{\alpha,\beta}(z)=W_{F,\gamma}(z/\lambda)$ and $p_z(\alpha,\beta)=B_{S_F}(\gamma)$ is independent of $z$ by \cref{lem:2-valuation-Walsh}.
	It follows that the support of $p_z+p_0$ has size at most $2q^2-1$.
	But a nonzero word of $\RM(m-1,4m)$ has weight at least $2^{3m+1}>2q^2-1$.
	Therefore $p_z=p_0$ everywhere.
	If $p_0=1$, then $W_{\alpha,\beta}(z)$ are odd multiples of $q$, which forces that $|W_{\alpha,\beta}(z)|=q$ by the Parseval identity.
	If $p_0=0$, the component is not bent.
	Consequently, $1+p_0=\ind_{S_T}$.
	Since the minimal weight of $\RM(m,4m)$ is $2^{3m}=q^3$, one has $\#S_T\ge q^3$.

	Since $\#S_F=q$, there are $(q-1)(q^2-1)$ non-bent components of $T$ off the axes.
	Thus
	\[
		\#S_T\le (q-1)(q^2-1)+(2q-1)<3q^3/2.
	\]
	By \cite[Theorem~5.2.1]{MacWilliamsSloane1977}, this implies that $\#S_T=q^3$ and $S_T$ is a linear space.
	Let $S_a=S_T\cap (K\times\{0\})$ and $S_b=S_T\cap (\{0\}\times K)$.
	Then $S_a$ and $S_b$ are also linear spaces, and
	\[
		\#S_a+\#S_b=\#S_T-(q-1)(q^2-1)+1=q^2+q.
	\]
	Therefore, one of them has size $q^2$, and the other has size $q$.
	After interchanging the exponents, we may assume that $S_a=K\times\{0\}$, $S_b=\{0\}\times k$ and then $S_T=K\times k$.
	After applying a common output Frobenius, the monomial classification \cite{HuWangXieLuo2021} forces $b=q+1$.

	For any $t\ne0$, the Fourier transform of $D_t T(x)=T(x+t)+T(x)$ vanishes outside $S_T$, because those components are bent.
	Then $\#(D_t T)^{-1}(y_1,y_2)$ is invariant under $S_T^\perp=\{0\}\times k$.
	Clearly,
	\[
		D_1 T(x)=\bigl((x+1)^a+x^a,(x+1)^b+x^b\bigr)
		=\bigl((x+1)^a+x^a,x^q+x+1\bigr),
	\]
	so the second coordinate lies in $k$.
	Since $D_1 T(x)=D_1 T(x+1)$, it follows that $\#(D_1 T)^{-1}(y_1,0)$ is even and $2q$ divides
	\[
		\#(D_1 x^a)^{-1}(y_1)=\sum_{y_2} \#(D_1 T)^{-1}(y_1,y_2)
		=q\#(D_1 T)^{-1}(y_1,0).
	\]
	Therefore, $\#\Im \bigl((x+1)^a+x^a\bigr)\le q^2/2q=q/2$.
	
	Since $h=1$ and $b=q+1$, it follows that $\gcd(a,q+1)=1$ and then $g=\gcd(a,N)\mid q-1$.
	It is easy to see that the solution set of $(x+1)^a=x^a$ contains neither $0$ nor $1$, and $x\mapsto (x+1)/x$ is a bijection onto $\mu_a\setminus\{1\}$.
	Therefore, $2q\mid g-1$ and then $g=1$.
	Thus $x^a$ is a permutation.
	Since $\#\Im \bigl((x+1)^a+x^a\bigr)\le q/2$, $x^a$ is binary linear by \cref{lem:power-image}, so its reduced exponent is a power of two.
\end{proof}

\subsection{The full-difference case}

In this section, we consider the case $h=q-1$.

\begin{lemma}
	\label[lemma]{lem:preimage-size-DtE}
	If $E$ is maximal and $E^{-1}(0)$ is an $m$-dimensional binary linear space, then the pre-image of $S_E^\perp$ under $E$ is $E^{-1}(0)$ and for nonzero $t\in E^{-1}(0)$,
	\[
		\#(D_tE)^{-1}(y)=\begin{cases}
			q,&y\in S_E^\perp,\\
			0,&y\notin S_E^\perp.
		\end{cases}
	\]
\end{lemma}

\begin{proof}
	For $\alpha\notin S_E$, the bent component $E_\alpha$ vanishes on $A=E^{-1}(0)$.
	Orthogonality gives
	\[
		\sum_{z\in A^\perp}W_{E,\alpha}(z)
		=q\sum_{x\in A}(-1)^{E_\alpha(x)}=q^2.
	\]
	Since $\#A=q$ and each $W_{E,\alpha}(z)=\pm q$, all are $+q$.
	In particular $W_{E,\alpha}(0)=q$ for every $\alpha\notin S_E$.
	Since $\#E^{-1}(0)=q$, one has $\#E^{-1}(v)=0$ for $0\ne v\in S_E^\perp$ by \cref{lem:preimage-size-E}.
	Therefore, the pre-image of $S_E^\perp$ under $E$ is $A$.

	For nonzero $t$, let $d_{E,t}(y)=\#(D_tE)^{-1}(y)$, which is periodic of period $S_E^\perp$ by \cref{lem:preimage-size-E}.
	If $t$ and $x$ are nonzero in $A$, then $E(x+t)=E(x)=0$.
	Thus $d_t(v)=d_t(0)\ge q$ for any $v\in S_E^\perp$.
	This concludes the result by $\sum_y d_t(y)=q^2$.
\end{proof}

\begin{theorem}\label{thm:full-difference}
	If $F$ is maximal and $h=q-1$, then $F$ is EA equivalent to either $x^{q+1}$ or $x^{2^i}(x+x^q)$ for some $0\le i<m$.
\end{theorem}

\begin{proof}
	If $s>1$, then $S_F=k$ by \cref{lem:common-factor-S-F}.
	If $s=1$, then $\gcd(a,q-1)=1$.
	For $\lambda\in k^*$, one has $F(\lambda x)=\lambda^aF(x)$ and $\lambda S_F=S_F$.
	Thus $S_F$ is a one-dimensional $k$-space, say $ck$.
	Since $S_F=S_F^2$, one obtains that $c=1$ and then $S_F=S_F^\perp=k$.

	Set $J=F+F^q$.
	Then for any $t\in k$, $F(x+t)=F(x)+y$ for some $y\in k$.
	Thus $J(x+t)=J(x)+y+y^q=J(x)$.
	By the assumptions, $F^{-1}(0)=\mu_h\cup\{0\}=k$.
	If $J(x)=0$, then $F(x)\in k$ and $x\in F^{-1}(0)=k$ by \cref{lem:preimage-size-DtE}.
	Choose $\omega$ with $\omega+\omega^q=1$, and let $e$ satisfy $1\le e\le q-1$ and $e\equiv a\pmod{q-1}$.
	Let $y=\Tr_{K/k}(x)=x+x^q$.
	Then $x-y\omega\in k$ and $J(x)=J(y\omega)=y^eJ(\omega)$.
	Since $\Tr_{K/k}(\omega^2)=1$, one has $J(\omega)^2=J(\omega^2)=J(\omega)$.
	It follows that $J(\omega)=1$ because $J^{-1}(0)=k$.
	Hence
	\begin{equation}\label{eq:full-trace-identity}
		x^a+x^b+x^{aq}+x^{bq}=(x+x^q)^e
		=\sum_{j\preceq e}x^{j+q(e-j)}.
	\end{equation}
	The exponents on the right hand side are positive and at most $q(q-1)<q^2-1$, and are distinct.
	The reduced left side has at most four monomials.
	This forces that $\wt(e)\le2$.

	If $\wt(e)=2$, write $e=2^i+2^j$ with $0\le i<j<m$.
	\cref{eq:full-trace-identity} gives
	\[
		\{a,b,aq,bq\}=\{2^i+2^j,q(2^i+2^j), 2^i+q2^j, q2^i+2^j\},
	\]
	so $\wt(a)=\wt(b)=2$, and $\{a,b\}$ consists of one element from each conjugate pair.
	By swapping the outputs and applying an output Frobenius, we may assume $\{a,b\}=\{2^i+2^j, q2^i+2^j\}$.
	Then $F(x)=x^{2^j}(x+x^q)^{2^i}$, which is EA equivalent to $x^{2^{j-i}}(x+x^q)$ via inverse output Frobenius.
	Since $x^{2^{m+r}}(x+x^q)=x^{2^r}(x+x^q)$, we can reduce the exponent modulo $m$.
	Thus $F(x)$ is EA equivalent to $x^{2^r}(x+x^q)$ for some $0\le r<m$.

	If $\wt(e)=1$, then two exponentials on the left hand side cancel.
	We may assume $a\equiv aq\pmod{N}$ and $b=2^j$.
	Then $a=(q+1)v$ for some $1\le v\le q-1$ and $2v\equiv a\equiv b\equiv 2^j\pmod{q-1}$.
	Hence $F(x)=x^{(q+1)2^{j-1}}+x^{2^j}$, which is EA equivalent to $x^{q+1}$.
\end{proof}

\section{The proper coprime branch: endpoint mask case}
\label{sec:proper-coprime-endpoint}

Throughout this and the next sections, we consider the proper coprime branch, i.e., $s=1$ and $1<h<q-1$.
We will classify the endpoint case $j=0,q-1$, which is completed by \cref{thm:all-endpoint}.
We will set $R=\frac{q-1}{h}$ as in \cref{lem:mask-arithmetic} from now on.

\subsection{Rigidity of the non-bent space}
\label{subsec:universal-S-F}

\begin{theorem}
	\label{thm:coefficient-B-t(q-1)-rigid}
	If $U\subseteq K$ is a Frobenius-invariant binary $m$-space, linear over $\BF_{2^r}$ for some $r\mid m$, then $[X^{t(q-1)}]B_U=1$ for any $1\le t\le 2^r$.
\end{theorem}

\begin{proof}
	Put $d=m/r$.
	By assumptions, the subspace polynomial has the form
	\[
		P_U(X)=\sum_{i=0}^d c_iX^{2^{ri}},\qquad c_i\in\BF_2,\quad c_0=c_d=1,
	\]
	which divides $X^{2^{2rd}}+X$ under composition.
	Let $f(T)=\sum_{i=0}^d c_iT^i$.
	Then
	\[
		g(T):=\frac{T^{2d}+1}{f(T)}=\sum_{i=0}^d g_iT^i,\quad g_0=g_d=1,
	\]
	and
	\[
		B_U(X)=1+\frac{X^{q^2}+X}{P_U(X)}=\sum_{i=1}^d g_iP_U(X)^{2^{ri}-1}.
	\]
	Since $\ell=t(q-1)=(t-1)q+(q-t)$, one has $\wt(\ell)=m$.
	Every exponent in $P_U^{2^{ri}-1}$ is a sum of $ri$ powers of two.
	If $i<d$, its weight is less than $m$, so only the term $P_U^{q-1}$ can contribute.
	Expand this term as
	\[
		P_U^{q-1}=\prod_{j=0}^{m-1}P_U^{2^j}
		=\prod_{j=0}^{m-1}\sum_{i=0}^d c_i X^{2^{ri+j}}
		=\sum_{i_0,\dots,i_{m-1}=0}^d\prod_{j=0}^{m-1} c_{i_j} X^{2^{ri_j+j}}.
	\]
	An exponent of weight $m$ can occur only without carries.
	For $0\le j_0<r$, if $2^{j_0}\preceq q-t$, then $\{ri_j+j:j\equiv j_0\pmod r\}=\{j:j\equiv j_0\pmod r\}$, which forces $i_j=0$.
	This contributes $c_0^d=1$.
	If $2^{j_0}\preceq t-1$, then $\{ri_j+j:j\equiv j_0\pmod r\}=\{m+j_0,j_0+r,\dots,j_0+r(d-1)\}$.
	It follows that $i_{j_0+u r}=\sigma(u)-u$, where $\sigma:\{0,\dots,d-1\}\to\{1,\dots,d\}$ is a bijection.
	This contribution is the permanent, equivalently the determinant $H_d$ in characteristic two, of
	\[
		(c_{v-u})_{0\le u\le d-1,\,1\le v\le d}, \qquad c_j=0\ (j<0).
	\]
	Since $H_0=g_0=1$, $H_j=\sum_{i=1}^j c_i H_{j-i}$ and $g_j=\sum_{i=1}^j c_ig_{j-i}$, one has $H_d=g_d=1$ by induction.
	Multiplication of the contributions of all residue classes proves the claim.
\end{proof}

\begin{theorem}
	\label{thm:proper-scalar-endpoint}
	If $F$ is maximal, $s=1$, $1<h<q-1$ and $r=\ord_h(2)<m$, then $S_F$ is linear over $\BF_{2^r}$, and $q+1\mid a$ or $q+1\mid b$.
\end{theorem}

\begin{proof}
	By \cref{lem:mask-arithmetic}, $(a-b)j+b(q-1)\equiv0\pmod N$ for some $j$ and $h\mid q-1$.
	This implies $r=\ord_h(2)\mid m$.
	If $\lambda\in\mu_h$, then $F(\lambda x)=\lambda^aF(x)$ and $\lambda^a S_F=S_F$.
	Since $\gcd(a,h)=1$, it follows that $S_F$ is stable under the binary span of $\mu_h$.
	It is easy to see that this space is a subfield containing $\BF_{2^r}$.
	Hence $S_F$ is linear over $\BF_{2^r}$.

	By \cref{lem:mask-arithmetic}, there is $RJ$ with $0\le J\le h$, such that
	\[
		aRJ+b(q-1-RJ)\equiv0\pmod N.
	\]
	Put
	\[
		H=2^r-1,\quad S=\frac{q-1}H,\quad L=\frac{HJ}h,\quad \ell=H(q-1).
	\]
	Then $L$ is an integer with $0\le L\le H$.
	\cref{thm:v2C,thm:coefficient-B-t(q-1)-rigid} with $t=H$ gives $\#A_{\ell,0}=[X^\ell]B_{S_F}=1$.
	Consider the congruence equation $aj+b(\ell-j)\equiv 0\pmod N$ with $0\le j\le \ell$.
	Clearly, $j_0=HRJ=(q-1)L$ is a solution.
	If $j$ is a solution, then $N\mid (a-b)(j-j_0)$ and $(q+1)S\mid (j-j_0)$.
	As $r< m$, we have $q-1>H^2$ and $(q+1)S>\ell$.
	Thus $j_0$ is the only possible solution in $[0,\ell]$ and $\#A_{\ell,0}=1$ forces $j_0\preceq \ell$.
	If $J\ne 0$, then $L\ne 0$ and $\wt(j_0)=\wt(\ell)=m$, which forces $j_0=\ell$, $L=H$, $J=h$.
	Therefore, $J=0$ or $h$, i.e., $q+1\mid b$ or $a$.
\end{proof}

\begin{lemma}
	\label[lemma]{lem:coefficient-implies-k}
	If $U\subseteq K$ is a Frobenius-invariant binary $m$-space and $[X^{t(q-1)}]B_U=1$ for all $1\le t\le q$, then $U=k$.
\end{lemma}

\begin{proof}
	Choose a binary basis $\beta_1,\ldots,\beta_m$ of $U^\perp$.
	As polynomial functions on $K$,
	\[
		B_U(X)=\ind_{K\setminus U}=1+\prod_{i=1}^m \bigl(1+\Tr(\beta_i X)\bigr)
		=1+\prod_{i=1}^m\Bigl(1+\sum_{j=0}^{n-1}\beta_i^{2^j}X^{2^j}\Bigr).
	\]
	Let $\ell=t(q-1)$ and $I_t=\supp (t-1)$.
	Then $\ell=q(t-1)+(q-t)$, $\wt(\ell)=m$, and $\supp(\ell)=(\{0,\dots,m-1\}\setminus I_t)\cup(m+I_t)$.
	Write $v_j=(\beta_1^{2^j},\ldots,\beta_m^{2^j})^{\top}$.
	Then
	\[
		[X^\ell]B_U(X)
		=\sum_{\{j_1,\dots,j_m\}=\supp (\ell)} \prod_{i=1}^m \beta_i^{2^{j_i}}
		=\det M_t,
	\]
	where the $j$-th column of $M_t$ is $v_{j+m}$ if $j\in I_t$; $v_{j}$ if $j\notin I_t$.
	In particular,
	\[
		M_1=(v_0,\dots,v_{m-1}),\qquad M_q=(v_m,\dots,v_{2m-1}).
	\]
	By assumptions, $\det M_t=1$.
	Let $M_q=M_1C$ and $M_t=M_1P$.
	Then the $j$-th column of $P$ is the $j$-th column of $C$ if $j\in I_t$; the standard column vector $e_j$ if $j\notin I_t$.
	Therefore, $\det P$ is the principal determinant $\det C_{I_t,I_t}$.
	This implies that $\det C_{I_t,I_t} =1$.

	For $A=C+I$, every nonempty principal minor consequently satisfies
	\[
		\det A_{S,S}=\sum_{T\subseteq S}\det C_{T,T}=0.
	\]
	Consider the directed graph with edge $i\to j$ whenever $A_{ij}\ne0$.
	There are no loops since $A_{ii}=0$.
	If a directed cycle existed, choose a shortest one $i_1\to\cdots\to i_r$.
	There is no extra edge between these vertices by shortestness, and thus the induced subgraph consists precisely of this directed cycle.
	The corresponding principal determinant $\det A_{S,S}$ then has exactly one nonzero term, i.e., $\det A_{S,S}\ne0$, a contradiction.
	Hence this graph is acyclic, and then it has a vertex of indegree zero.
	Thus $A$ has a zero column, say column $s$.
	It follows that $v_{m+s}=v_s$, so each $\beta_i^q=\beta_i$.
	Therefore, $U^\perp=k$ and $U=k$.
\end{proof}

\begin{theorem}
	\label{thm:notcoprime-properh-k}
	If $F$ is maximal, $s=1$, and $1<h<q-1$, then $S_F=k$.
\end{theorem}

\begin{proof}
	Put $r=\ord_h(2)$.
	If $r=m$, then scalar invariance makes $S_F$ a one-dimensional $k$-space.
	Write $S_F=\gamma k$ for some nonzero $\gamma$.
	Frobenius invariance gives $\gamma^2 k=\gamma k$, which implies $\gamma\in k^*$ and $S_F=k$.
	
	If $r<m$, then $q+1\mid a$ or $q+1\mid b$ by \cref{thm:proper-scalar-endpoint}.
	We may assume that $q+1\mid b$.
	Then $\gcd(a,q+1)=1$ since $s=1$.
	Let $\ell=t(q-1)$, $1\le t\le q$.
	If $j\in A_{\ell,0}$, then $j\preceq\ell$ and $aj+b(\ell-j)\equiv0\pmod N$.
	Reduction modulo $q+1$ forces $j=(q+1)u$ with $0\le u<q-1$.
	The two $m$-bit blocks of $(q+1)u$ are equal, whereas those of $\ell$ are complementary.
	Thus $j=0$.
	Clearly, $0\in A_{\ell,0}$ because $q+1\mid b$.
	By \cref{thm:v2C}, one has $[X^\ell]B_{S_F}=1$.
	Hence $S_F=k$ by \cref{lem:coefficient-implies-k}.
\end{proof}

\begin{proposition}
	\label[proposition]{pro:coprime-properh-endpoint-v2Walsh}
	If $F$ is maximal, $s=1$, $1<h<q-1$, and $q+1\mid b$, then $\gcd(a,N)=1$, and every Walsh value of the monomial map $x^a$ is divisible by $2q$.
\end{proposition}

\begin{proof}
	Since $x^b\in k$, one has $F_\beta(x)=\Tr(\beta x^a)$ for any $\beta\in k^*\subseteq S_F=k$.
	Thus $2q\mid W_{F,\beta}(z)=W_{x^a,\beta}(z)$.
	Put $g=\gcd(a,N)$.
	Then $\gcd(g,q+1)=1$.
	Since $[K^*:(K^*)^a]=g$ and $[K^*:k^*]=q+1$, one has $K^*=k^*(K^*)^a$.
	For any $\alpha\in K^*$, write $\alpha=\beta\lambda^a$ where $\beta\in k^*$ and $\lambda\in K^*$.
	Then $W_{x^a,\alpha}(z)=W_{x^a,\beta}(\lambda^{-1}z)$ is divisible by $2q$.
	For $z\ne 0$,
	\[
		W_{x^a,\alpha}(z)=1+\frac{1}{N}\sum_{j=0}^{N-1} G(j)G\bigl((-aj)_N\bigr)\omega^{j}(\alpha) \omega^{-aj}(z).
	\]
	If $g>1$, set $S=N/g$.
	Since $G(0)=-1$, for $1\le \ell \le g-1$,
	\[
		\sum_{\alpha\in K^*}\sum_{z\in K^*}W_{x^a,\alpha}(z)\omega^{-\ell S}(\alpha)
		=-NG(\ell S)
	\]
	is divisible by $2q$ in $\CO$.
	Since $N$ is odd, divisibility by $2q$ gives $ \nu_2\bigl(G(\ell S)\bigr)\ge m+1$, hence $\wt(\ell S)\ge m+1$ by the Stickelberger congruence theorem.
	Thus $n=\wt(S)+\wt(N-S)\ge 2(m+1)$, a contradiction.
	Hence $g=1$.
\end{proof}

\subsection{Classification in endpoint mask case}

\begin{theorem}\label{thm:endpoint-span-classification}
	If $F$ is maximal with $b=(q+1)c$, $s=1$, $1<h<q-1$, and $\ord_R(2)=m$, then
	\[
		a\equiv2^u\pmod N,\qquad c\equiv2^v\pmod{q-1}
	\]
	for some $u,v$.
	In particular, $F$ is EA equivalent to the norm.
\end{theorem}

\begin{proof}
	By \cref{thm:notcoprime-properh-k,pro:coprime-properh-endpoint-v2Walsh}, $S_F=k$ and $\gcd(a,N)=1$.
	Let $d\in\{1,\ldots,q-2\}$ satisfy $d\equiv ca^{-1}\pmod{q-1}$.
	We first prove that all Boolean functions
	\[
		f_{\alpha,\beta}(x)=\Tr(\alpha x^a)+\Tr'(\beta x^b),
		\qquad \alpha\in K^*,\ \beta\in k^*,
	\]
	are bent.
	For $\gamma\in K\setminus k$, $F_\gamma$ is bent and then $f_{\gamma,\eta}$ is bent, where $\eta=\gamma+\gamma^q\ne 0$.
	Clearly, $f_{\gamma,\eta}(\lambda x)=f_{\alpha,\beta}(x)$, where $\alpha=\gamma \lambda^a$ and $\beta=\eta\lambda^b$.
	Set $z=\gamma/\eta$ and $t=z^{1+q}$.
	Then $z+z^q=1$ and
	\[
		\beta=\frac{\alpha^{(q+1)d}\eta}{\gamma^{(q+1)d}}
		=\alpha^{(q+1)d} \eta^{1-2d} t^{-d}.
	\]
	Since $z\notin k$, the minimal polynomial of $z$ over $k$ is $X^2+X+t$.
	Thus the possible $t$ are exactly the elements in $\Tr'^{-1}(1)$.
	Let $H=(k^*)^{1-2d}$. Since $a$ is coprime to $N$,
	\[
		\gcd(1-2d,q-1)=\gcd(a-2c,q-1)=h,
	\]
	so $\# H=R$.
	The binary span of $H$ is a subfield, say $\BF_{2^e}$.
	Then $H\subseteq \BF_{2^e}^*$ and $R\mid (2^e-1)$.
	Since $\ord_R(2)=m$, this field is precisely $k$.
	If all $wH\subseteq \Tr'^{-1}(0)$, then $x\mapsto \Tr'(wx)$ is zero on $H$, hence on $k$, a contradiction.
	Hence every $wH$ contains an element of absolute trace one.
	Since $\gcd(d,h)=1$ by $h\mid 2d-1$, $x^{-d}$ permutes $k^*/H$.
	Therefore, $\eta^{1-2d} t^{-d}$ takes each element in $k^\times$.
	Since $x^a$ is a permutation, there exists $\gamma$ and $\lambda$ for any pair $(\alpha,\beta)$.
	This proves the bentness of all $f_{\alpha,\beta}$.

	Fix $\beta\ne0$ and $\xi\in K$.
	Since $x^a$ is a permutation, one has
	\[
		\sum_{\alpha}W_{f_{\alpha,\beta}}(\xi)^2
		=\sum_{\alpha,x,y}(-1)^{\Tr'(\beta(x^b+y^b))}\psi(\xi(x+y))\psi(\alpha(x^a+y^a))
		=\sum_{x^a=y^a} q^2=q^4.
	\]
	Since $W_{f_{\alpha,\beta}}(\xi)^2=q^2$ for all nonzero $\alpha$, it follows that $W_{f_{0,\beta}}(\xi)^2=q^2$ and $f_{0,\beta}$ is bent.
	Therefore, $x^b$ is maximal on $k$.
	The monomial classification \cite{HuWangXieLuo2021} gives $c\equiv2^j\pmod{q-1}$ for some $j$.
	The substitution $y=x^a$ gives
	\[
		W_{f_{\alpha,\beta}}(0)=\sum_{y}
		(-1)^{\Tr'(\beta y^{(q+1)d})}\psi(\alpha y)=\pm q
	\]
	for any $\alpha$.
	Therefore, $y^{(q+1)d}$ is bent on $k$.
	Applying the same monomial classification gives $d\equiv2^i\pmod{q-1}$ for some $i$, and consequently $a\equiv2^{j-i}\pmod{q-1}$.

	For $t\ne0$, $z\in K$ and $w\in k$, put
	\[
		d_t(z,w)=\# \bigl(D_t (x^a,x^b)\bigr)^{-1}(z,w),
		\quad
		\delta_t(z)=\sum_w d_t(z,w)=\#(D_t x^a)^{-1}(z).
	\]
	The Fourier transform of $d_t$ on $K\times k$ is
	\[
		\widehat d_t(\alpha,\beta)
		=\sum_{z,w}d_t(z,w)
			(-1)^{\Tr(\alpha z)+\Tr'(\beta w)}
		=\AC_{f_{\alpha,\beta}}(t),
	\]
	which is zero by bentness when $\beta\ne 0$.
	The Fourier transform of $\delta_t$ on $K$ is $\widehat d_t(\alpha,0)$.
	Fourier inversion on $K\times k$ therefore gives
	\[
		d_t(z,w)
		=\frac1{q^3}\sum_{\alpha}\widehat d_t(\alpha,0)(-1)^{\Tr(\alpha z)}
		=\frac{\delta_t(z)}q
		=\frac{\#(D_t x^a)^{-1}(z)}q.
	\]
	In particular, this count is independent of $w$.
	For any $\lambda_1,\lambda_2\in k$, a direct calculation gives $(D_t(x^a,x^b))(\lambda_1 t,\lambda_2 t)=(t^a,t^b)$.
	Thus $d_t(t^a,t^b)\ge q$ and then $\delta_t(t^a)\ge q^2$.
	Consequently, $(x+t)^a+x^a=t^a$ for every $x,t\in K$.
	Hence $x^a$ is binary linear, which forces $a$ to be a power of two modulo $N$.
\end{proof}

We now remove the spanning hypothesis by an exact Fourier identity and the equality case of Cauchy--Schwarz.

\begin{lemma}
	\label[lemma]{lem:quadratic-cone-rigidity}
	Let $e\mid m$, $p=2^e$, and $L=\BF_p\subseteq k$. Put
	\[
		Q(x)=\Tr_{k/L}(x^{1+q}),\quad
		Z=Q^{-1}(0),\quad
		S=\#Z=\frac{q^2-(p-1)q}{p}.
	\]
	Suppose a Boolean function $f:K\to\BF_2$ satisfies $f|_Z=0$ and $W_f(\alpha)^2=q^2$ for every $\alpha\notin Z$.
	Then $W_f(0)\ge -q$.
	If $W_f(0)=-q$, then $W_f(\alpha)=-q$ for every $\alpha\in Z$; in particular, $f$ is bent.
\end{lemma}

\begin{proof}
	Let $S_{\alpha,\beta}=\sum_x (-1)^{\Tr'(\beta x^{1+q})+\Tr(\alpha x)}$ for $(\alpha,\beta)\in K\times L$.
	If $\beta \ne 0$, set $z=\alpha^q/\beta$.
	Then
	\begin{align*}
		&\beta(x+z)^{1+q}+\Tr_{K/k}\bigl(\alpha (x+z)\bigr)\\
		={}&\beta x^{1+q}+(\beta z+\alpha^q)x^q+(\beta z^q+\alpha)x+\beta z^{1+q}+\Tr_{K/k}(\alpha z)\\
		={}&\beta x^{1+q}+\beta z^{1+q}
		=\beta x^{1+q}+\alpha^{1+q}/\beta.
	\end{align*}
	Since
	\[
		\sum_x (-1)^{\Tr'(\beta x^{1+q})}
		=1+(q+1)\sum_{y\in k^*}(-1)^{\Tr'(\beta y)}=-q,
	\]
	it follows that
	\[
		S_{\alpha,\beta}
		=\sum_x (-1)^{\Tr'(\beta x^{1+q})+\Tr'(\alpha^{1+q}/\beta)}
		=-q (-1)^{\Tr_{L/\BF_2}(Q(\alpha)/\beta)},
	\]
	and
	\[
		\sum_{\beta\in L}S_{\alpha,\beta}
		=S_{\alpha,0}-q\sum_{\beta\in L^*} (-1)^{\Tr_{L/\BF_2}(Q(\alpha)/\beta)}\\
		=q^2\ind_{\{0\}}(\alpha)-q(p\ind_Z(\alpha)-1).
	\]
	Since
	\[
		\ind_Z(x)=\frac{1}{p}\sum_{\beta\in L}(-1)^{\Tr_{L/\BF_2}(\beta Q(x))}
		=\frac{1}{p}\sum_{\beta\in L}(-1)^{\Tr'(\beta x^{1+q})},
	\]
	it follows that
	\[
		\widehat{\ind_Z}(\alpha)
		=\sum_x \ind_Z(x) (-1)^{\Tr(\alpha x)}
		=\frac 1p \sum_{\beta\in L} S_{\alpha,\beta}
		=\frac qp+\frac{q^2}{p}\ind_{\{0\}}(\alpha)-q\ind_Z(\alpha).
	\]
	Since $f=0$ on $Z$, one has
	\[
		\sum_{\alpha\in Z}W_f(\alpha)
		=\sum_{\alpha\in Z}\sum_x (-1)^{f(x)+\Tr(\alpha x)}
		=\sum_x (-1)^{f(x)}\widehat{\ind_Z}(x)
		=\frac qp W_f(0)+\frac{q^2}{p}-qS.
	\]
	The Parseval identity and the assumed values outside $Z$ give $\sum_{\alpha\in Z} W_f(\alpha)^2=S q^2$.
	Thus the Cauchy--Schwarz inequality gives
	\begin{equation}\label{eq:CS-inequality-over-Z}
		\sum_{\alpha\in Z} W_f(\alpha)\ge-qS,
	\end{equation}
	where equality holds if and only if all $W_f(\alpha)$ are equal.
	Therefore $W_f(0)\ge-q$.
	If $W_f(0)=-q$, then equality holds in \cref{eq:CS-inequality-over-Z} and hence $W_f(\alpha)=-q$ on $Z$.
\end{proof}

\begin{lemma}
	\label[lemma]{lem:endpoint-relative-trace-coverage}
	Suppose $F$ is maximal with $b=(q+1)c$, $s=1$, $1<h<q-1$.
	Put
	\[
		e=\ord_R(2),\quad L=\BF_{2^e},
		\qquad d\equiv ca^{-1}\pmod{q-1},\quad 1\le d\le q-2.
	\]
	For $\beta\in k^*$, define $g_\beta(x)=\Tr'(\beta x^{(q+1)d})$.
	Then
	\begin{equation}\label{eq:endpoint-coverage-cone}
		W_{g_\beta}(\alpha)^2=q^2\quad\text{whenever}\quad \Tr_{k/L}(\alpha^{1+q}\beta^{-2})\ne0.
	\end{equation}
\end{lemma}

\begin{proof}
	\cref{thm:notcoprime-properh-k,pro:coprime-properh-endpoint-v2Walsh} give $S_F=k$ and $\gcd(a,N)=1$.
	Thus $P(x)=x^a$ is a permutation.
	As in the proof of \cref{thm:endpoint-span-classification},
	\[
		f_{\alpha,\beta}(x)=\Tr(\alpha x^a)+\Tr'(\beta x^b)
	\]
	whenever
	\[
		\rho:=\frac{\beta}{\alpha^{d(1+q)}}
		=\eta^{1-2d}t^{-d},\quad \eta\in k^*,\quad \Tr'(t)=1.
	\]

	Let $H=(k^*)^{1-2d}$.
	The binary span of $H$ is $L$ and the quotient group $k^*/H$ has order $h$.
	Since $t^{-d}\in\rho H$, $t\in\rho^{-2}H$ because $2d\equiv1\pmod h$.
	Consequently, $(\eta,t)$ exists precisely when $\rho^{-2}H\cap \Tr'^{-1}(1)\ne\emptyset$.
	This happens if and only if $v\mapsto \Tr'(\rho^{-2}v)=\Tr_{L/\BF_2}\bigl(v\Tr_{k/L}(\rho^{-2})\bigr)$ cannot vanish, if and only if $\Tr_{k/L}(\rho^{-2})\ne0$.

	Write $2d-1=hu$.
	Since $\alpha^{(q+1)hu}\in H\subseteq L^*$,
	\[
		\Tr_{k/L}(\rho^{-2})
		=\alpha^{(q+1)hu} \Tr_{k/L}(\alpha^{q+1}\beta^{-2}).
	\]
	Thus $\Tr_{k/L}(\alpha^{1+q}\beta^{-2})\ne0$ guarantees the bentness of $f_{\alpha,\beta}$.
	Substituting $y=x^a$ at zero input frequency gives $W_{f_{\alpha,\beta}}(0)=W_{g_\beta}(\alpha)$, proving the assertion.
\end{proof}

\begin{theorem}
	\label{thm:all-endpoint}
	Suppose $F$ is maximal, $b=(q+1)c$, $s=1$, $1<h<q-1$.
	Then $F$ is EA equivalent to $x^{q+1}$.
	In particular, $\ord_h(2)<m$ and $\ord_R(2)=m$.
\end{theorem}

\begin{proof}
	Use the notation of \cref{lem:quadratic-cone-rigidity,lem:endpoint-relative-trace-coverage}.
	Write $2d-1=hu$.
	For $x\ne0$ and $\beta\in k^*$, set
	\[
		f_\beta(x)=g_\beta(\beta^{-1}x)
		=\Tr'(\beta^{-2hu}x^{hu+1})
		=\Tr_{L/\BF_2}\bigl(\beta^{-2hu} x^{(q+1)hu} Q(x)\bigr).
	\]
	Then $f_\beta|_Z=0$.
	The change of variable $y=\beta^{-1}x$ gives
	\[
		W_{f_\beta}(\alpha)=W_{g_\beta}(\alpha\beta).
	\]
	If $\alpha\notin Z$, then $\Tr_{k/L}((\alpha\beta)^{q+1}\beta^{-2})=Q(\alpha)\ne 0$, and \cref{lem:endpoint-relative-trace-coverage} gives $W_{f_\beta}(\alpha)^2=q^2$.
	Therefore, \cref{lem:quadratic-cone-rigidity} proves $W_{f_\beta}(0)\ge-q$ for every $\beta\ne0$.

	Define
	\[
		T_\beta=\sum_{y\in k}(-1)^{\Tr'(\beta y^d)}.
	\]
	Then
	\[
		W_{f_\beta}(0)=W_{g_\beta}(0)
		=1+(q+1)\sum_{y\in k^*}(-1)^{\Tr'(\beta y^d)}
		=(q+1)T_\beta-q,
	\]
	so $T_\beta\ge0$ for every $\beta\ne0$.
	On the other hand,
	\[
		\sum_{\beta\in k^*}T_\beta
		=(q-1)+\sum_{y\in k^*}\sum_{\beta\in k^*}(-1)^{\Tr'(\beta y^d)}
		=(q-1)-(q-1)=0.
	\]
	Thus every $T_\beta=0$, and every $W_{f_\beta}(0)=-q$.
	\cref{lem:quadratic-cone-rigidity} now proves the bentness of each $f_\beta$, and hence each $g_\beta$.
	This proves full bentness from the partial spectral coverage.

	View the map $g(y)=y^{(q+1)d}$ on $k$ as a map $\tilde g$ into $K$.
	Then $\tilde g_\alpha=g_{\Tr_{K/k}(\alpha)}$, which is bent if $\Tr_{K/k}(\alpha)\in k^*$.
	Thus $\tilde g$ has $q^2-q$ bent components.
	The monomial classification \cite{HuWangXieLuo2021} implies $d\equiv2^j\pmod{q-1}$ for some $0\le j<m$.
	It follows that
	\[
		h=\gcd(1-2d,q-1)=2^{\gcd(j+1,m)}-1.
	\]
	The hypothesis $1<h<q-1$ makes $h\le\sqrt q-1$.
	Set $e=\ord_R(2)\mid m$.
	Then $2^e-1\ge R=(q-1)/h\ge\sqrt q+1$, which forces $e=m$, and \cref{thm:endpoint-span-classification} gives $a\equiv2^u$ and $c\equiv2^v$ in their respective moduli.
	Subtracting its linear term and applying an output Frobenius gives $x^{q+1}$.
	Finally, $h=2^t-1>1$ has $\ord_h(2)=t<m$.
\end{proof}

\section{The proper coprime branch: nonendpoint mask case}
\label{sec:proper-coprime-nonendpoint}

In this section, we will exclude the nonendpoint case.
This case splits into three subcases according to the order of $2$ modulo $R$: $-1\notin\langle2\rangle\subseteq (\BZ/R\BZ)^*$; $-1\in\langle2\rangle\subseteq (\BZ/R\BZ)^*$ with $R>3$; and $R=3$ (see \cref{tab:nonendpoint-cases}).

\begin{table}[hbtp]
	\centering
	\caption{Classification of nonendpoint cases}
	\label{tab:nonendpoint-cases}
	\begin{tabular}{|c|>{\centering\arraybackslash}m{3.5cm}|c|}
		\hline
		Condition on $R$ & Tool & Conclusion \\
		\hline
		$-1 \notin \langle 2 \rangle \subseteq (\BZ/R\BZ)^*$ & Fourier identities and binary weight analysis & \cref{cor:no-minus-one-complete} \\
		\hline
		$-1 \in \langle 2 \rangle \subseteq (\BZ/R\BZ)^*$ and $R>3$ & Base-$p$ expansion and state changes & \cref{cor:only-R-three} \\
		\hline
		$R=3$ & Exact reverse-bit constraints & \cref{cor:R3-no-maximal} \\
		\hline
	\end{tabular}
\end{table}

\subsection{The full-mask condition and the half-block branch}

\begin{proposition}
	\label[proposition]{pro:coprime-properh-coefH-XOR}
	Suppose $F$ is maximal, $s=1$, and $1<h<q-1$.
	Let $A_{q-1,0}=\{j\}$ , $\kappa=j+1$, and
	\[
		\pi_\kappa(t)=\bigl(\kappa t\bmod{(q+1)}\bigr)-1.
	\]
	Here residues modulo $q+1$ are taken in $\{0,\ldots,q\}$.
	Then $A_{t(q-1),0}\ne\emptyset,\forall t$ implies
	\begin{equation}
		\label{eq:full-mask-condition}
		\gcd(\kappa,q+1)=1,\qquad
		R\mid (t-1)\XOR \pi_\kappa(t)
		\quad(1\le t\le q),
	\end{equation}
	which implies $\#A_{t(q-1),0}=1,\forall t$.
	In particular, every maximal binomial in the proper coprime branch satisfies these conditions.
\end{proposition}

\begin{proof}
	Put $M=R(q+1)=N/h$.
	Since $\ell=t(q-1)=(q-t)+(t-1)q$, any $j\in A_{\ell,0}$ can be written as $j=A+Bq$ with $A\preceq q-t$ and $B\preceq t-1$.
	Since $RJt$ is a solution of the congruence equation $aj+b(\ell-j)\equiv 0\pmod N$, one has $M\mid (j-RJt)$.
	Equivalently, $R\mid W$ and $(q+1)\mid A-B-RJt$ by reduction modulo $R$ and $q+1$.

	Because the two $m$-bit blocks of $\ell$ are complementary, the support of $W:=A+B$ is the disjoint union of supports of $A=W\AND (q-t)$ and $B=W \AND (t-1)$.
	In particular, $W$ determines $A$, $B$ and then $j$ uniquely.
	Now
	\[
		\bigl(W \XOR (t-1)\bigr)+1=W+t-2(W\AND (t-1))=A-B+t.
	\]
	Thus
	\[
		(q+1)\mid A-B-RJt\iff (W \XOR (t-1))+1\equiv \kappa t\pmod{q+1}.
	\]
	Set $g=\gcd(\kappa,q+1)$.
	If $g=1$, the right side is nonzero for $1\le t\le q$, and then $W\XOR(t-1)=\pi_\kappa(t)$.
	If $g>1$, then there is no such $W$ for $t=(q+1)/g$.
	Hence $A_{\ell,0}\ne\emptyset,\forall \ell$ implies that $g=1$ and $R\mid (t-1)\XOR \pi_\kappa(t)$, which implies $\#A_{\ell,0}=1,\forall\ell$.
	The last assertion follows from \cref{thm:notcoprime-properh-k} and $B_k(X)=\sum_{t=1}^q X^{t(q-1)}$.
\end{proof}

Because $(t-1)\XOR \pi_{q+1-\kappa}(t)=q-1-\bigl((t-1)\XOR \pi_\kappa(t)\bigr)$ and $R\mid q-1$, replacing $\kappa$ by $q+1-\kappa$ preserves \cref{eq:full-mask-condition}.
We may therefore assume $1\le\kappa\le q/2$ if necessary.

\begin{lemma}
	\label[lemma]{lem:first-carry}
	Suppose $F$ is maximal, $s=1$, and $1<h<q-1$.
	Let $A_{q-1,0}=\{j\}$, $\kappa=j+1$, $\theta=\kappa/(q+1)$, and $c_i=\lfloor(2^i+1)\theta\rfloor$ for $0\le i\le m$.
	Assume that $1<\kappa\le q/2$, $\gcd(\kappa,q+1)=1$, and $R\mid(t-1)\XOR\pi_\kappa(t)$ for all $1\le t\le q$.
	Then $c_i\equiv\varepsilon_i2^i\pmod R$ for some $\varepsilon_i\in\{0,1\}$.

	For $0\le i<m$,
	\begin{equation}\label{eq:actual-mask-bit}
		\varepsilon_i\equiv1+\kappa+[\kappa-1-c_i]_i\pmod2,
	\end{equation}
	where $[z]_i$ denotes binary digit $i$ of a nonnegative integer $z$.
	If $u$ is the first index with $c_u>0$, then $c_u=1$ and $2^u\equiv1\pmod R$.
	Moreover, $v_2(\kappa)=u$ if $\kappa$ is even; $v_2(\kappa-1)>u$ if $\kappa$ is odd.
\end{lemma}

\begin{proof}
	Let $\delta_i=c_i-2c_{i-1}$ for $1\le i\le m$.
	Clearly, $c_0=0$ and $c_m=\kappa$.
	Writing $\theta(2^{i-1}+1)=c_{i-1}+u$ with $0\le u<1$ 	gives $\delta_i=\lfloor2u-\theta\rfloor\in\{-1,0,1\}$.
	For $i<m$, set
	\[
		y=\pi_\kappa(2^i+1)=\kappa(2^i+1)-c_i(q+1)-1
		\equiv 2^i-2c_i\pmod R.
	\]
	Since $y=-qc_i+\kappa 2^i+\kappa-1-c_i$, one has $[y]_i\equiv \kappa+[\kappa-1-c_i]_i\pmod 2$.
	Since $R$ divides $2^i\XOR y=2^i+y-2(2^i\AND y)$, one has
	\[
		c_i\equiv 2^i-(2^i\AND y)\equiv 2^i(1-[y]_i)\pmod R
	\]
	and $\varepsilon_i=1-[y]_i\equiv 1+\kappa+[\kappa-1-c_i]_i\pmod 2$.
	Since $R\mid j=\kappa-1$, one has $\varepsilon_m=1$.
	Clearly, $\varepsilon_0=0$ and $\delta_i\equiv(\varepsilon_i-\varepsilon_{i-1})2^i\pmod R$.

	If $\kappa$ is even, $[\kappa-1]_i=1$ for $0\le i<u$ and $[\kappa-2]_u=0$ by \cref{eq:actual-mask-bit}, which forces $v_2(\kappa)=u$.
	If $\kappa$ is odd, $[\kappa-1]_i=0$ for $0\le i<u$ and $[\kappa-2]_u=1$, which forces $v_2(\kappa-1)>u$.
\end{proof}

\begin{remark}
	Since $\gcd(\kappa,q+1)=1$, $(2^i+1)\theta$ is not an integer for $i<m$.
	Hence $\kappa-1-c_i=\lfloor(q-2^i)\theta\rfloor$, whose binary digit $i$ is $\lfloor(2^{m-i}-1)\theta\rfloor\bmod2$.
	Thus the actual-bit constraint also has the exact form
	\[
		b_i=\lfloor(2^i-1)\theta\rfloor,\qquad \varepsilon_i\equiv1+\kappa+b_{m-i}\pmod2\quad(0\le i<m).
	\]
	For $R=3$ this must be imposed together with
	\[
		c_i-2c_{i-1}=(-1)^i(\varepsilon_i-\varepsilon_{i-1}).
	\]
	The two-valued residue condition alone does not encode this reversed bit constraint.
	These identities are necessary conditions.
	Their use together with nonsingleton inputs gives the complete $R=3$ classification in \cref{thm:R3-mask-complete} below.
\end{remark}

\begin{proposition}
	\label[proposition]{pro:full-R-endpoint}
	Suppose $F$ is maximal, $s=1$, and $1<h<q-1$.
	Put $e=\ord_R(2)$, $p=2^e$, and $j$ in \cref{lem:mask-arithmetic}.
	If $e=m$, then $j=0$ or $q-1$.
	If $e=m/2$, then $j=p-1$ or $j=p(p-1)$.
\end{proposition}

\begin{proof}
	Use notations of \cref{lem:first-carry}.
	If $e=m$, then $u=m$ and $\kappa=c_m=1$.
	Undoing the symmetry gives $\kappa=1$ or $q$, i.e., $j=0$ or $q-1$.

	Suppose $e=m/2$.
	If $u=m$, then $\kappa=c_m=1$.
	If $u=e$, then changes of $\varepsilon_i$ can occur at $e$ and $2e$, and possibly at $3e/2$ if $R\mid s+1$ for $s=2^{e/2}$.
	Since $\varepsilon_0=0$ and $\varepsilon_m=1$, there are odd changes.
	\begin{itemize}
		\item Change at $e$ gives $\kappa=c_m=2^ec_e=p$.
		\item Changes at $e,3e/2,2e$ and gives $\delta_{e}=\delta_{3e/2}=\delta_{2e}=1$.
		Thus $\kappa=c_m=p+s+1$, and $R\mid s+1$.
		Taking $t=p-s+1$, then $(t-1)\XOR\pi_\kappa(t)=(p-s)\XOR(p-1)=s-1$ is divisible by $R$, impossible for odd $R>1$.
	\end{itemize}
	Hence $\kappa=1,p$.
	Undoing the symmetry gives $\kappa=1,q,p,q+1-p$.
\end{proof}

\begin{proposition}
	\label[proposition]{pro:half-block-normalization}
	Suppose $m=2e$, $p=2^e$.
	If $F$ is maximal and $p-1\in A_{q-1,0}$, then after a simultaneous Frobenius rotation of the exponents,
	\[
		a+pb\equiv D\pmod N,
	\]
	where $D=N/(p-1)=1+p+p^2+p^3$.
\end{proposition}

\begin{proof}
	The congruence equation gives $a+pb\equiv cD\pmod N$ for some $0\le c<p-1$.
	Set $g=\gcd(c,p-1)$, $d=(p-1)/g$, $j=d$, $i=pd$ and $\ell=(p+1)d\le q-1<M$.
	Then $j,i\preceq \ell$ and $aj+bi\equiv0\pmod N$, i.e., $j\in A_{\ell,0}$.
	By \cref{thm:v2C,lem:mask-arithmetic}, $A_{\ell,0}=\{j\}$ and $\nu_2(C_{\ell,0})=\wt(\ell)=2\wt(d)$.
	Since $q\mid C_{\ell,0}$, we get $\wt(d)\ge e$.
	Since $d\preceq p-1$, one has $d=p-1$ and $g=1$.

	Take $d=(-c^{-1})_{p-1}\in\{1,\ldots,p-2\}$ with the same $j,i$.
	Then $(-aj-bi)_N=D$ has weight four.
	The same uniqueness argument gives $\nu_2(C_{\ell,D})=2\wt(d)+4\ge m+1$.
	Hence $\wt(d)\ge e-1$.
	Since $d<p-1$, $\wt(d)=e-1$ and $d=p-1-2^u$ for some $u$.
	Therefore $c2^u\equiv1\pmod{p-1}$.
	Multiplying both exponents by $2^u$ modulo $N$ proves the assertion.
\end{proof}

\begin{theorem}
	\label{thm:half-block-complete-exclusion}
	Let $p=2^e$, $e\ge2$, $q=p^2$, $N=p^4-1$, and $D=N/(p-1)$.
	If
	\[
		a+pb\equiv D\pmod N,\quad s=1,\quad1<h<q-1,\quad R=\frac{q-1}h\mid p-1,
	\]
	then $F$ is not maximal.
\end{theorem}

\begin{proof}
	Write $M=N/h=R(q+1)$.
	Fix any even integer $j$ with $0\le j\le p-4$, and put $A=j+1$.
	Consider the two cases:
	\begin{itemize}
		\item $i_0=pj+D$, $\ell=j+i_0=A+pA+p^2+p^3$;
		\item $i_0=p^3j+D$, $\ell=j+i_0=A+p+p^2+p^3A$.
	\end{itemize}
	In both cases, $j$ and $i_0$ have disjoint binary supports, $0<\ell<N$, and
	\[
		\wt(\ell)=2\wt(j)+4,\qquad \ell\equiv(p+1)(j+2)\not\equiv0\pmod{q-1}.
	\]
	We claim that $j$ is the unique submask $j'\preceq\ell$ satisfying $j'\equiv j\pmod M$.
	Write $j'=r+pt+p^2c+p^3d$.
	Thus $j'\equiv r-c+p(t-d)\equiv j\pmod{q+1}$.
	\begin{itemize}
		\item If $i_0=pj+D$, then $r,t\preceq A$ and $c,d\in\{0,1\}$.
		In this case, $r-c+p(t-d)\in[-1-p,(p+1)A]$, $-1-p>j-q-1$, and $(p+1)A<j+q+1$.
		\item If $i_0=p^3j+D$, then $r,d\preceq A$ and $t,c\in\{0,1\}$.
		In this case, $r-c+p(t-d)\in[-1-pA,p+A]$, $-1-pA>j-q-1$, and $p+A<j+q+1$.
	\end{itemize}
	It follows that $r-c+p(t-d)=j$ and $j'=j+(c+pd)(q+1)$.
	The congruence modulo $M$ requires $R\mid c+pd$.
	Since $p\equiv1\pmod R$ and $R\ge3$ is odd, this is possible only when $c=d=0$.

	Let $a_0,b_0\in\{0,\ldots,p-2\}$ represent $a,b$ modulo $p-1$.
	Then $a_0+b_0\equiv a+pb\equiv D\equiv 4\pmod{(p-1)}$.
	It follows that $a_0=0$ or $b_0=0$ or $a_0\ge 3$ is odd or $b_0\ge 3$ is odd or $a_0=b_0=2$.
	We will show that all cases are impossible.

	If $a_0=b_0=2$, then $\gcd(b,q+1)=1$ since $a\equiv -pb\pmod{q+1}$ and $s=1$.
	Since $a-b\equiv(p+1)(p^2+1-b)\pmod N$, one has $h=(p+1)\gcd(2-b,p-1)=q-1$, which contradicts assumptions.

	If $b_0=0$, choose $j=0$ and $i_0=pj+D$; if $b_0\ge 3$ is odd, choose $j=p-1-b_0$ and $i_0=pj+D$.
	Then $j\le p-4$ is even and
	\[
		aj+bi_0\equiv(a+pb)j+bD\equiv D(j+b)\equiv0\pmod N.
	\]
	If $a_0=0$, choose $j=0$ and $i_0=p^3j+D$; if $a_0\ge 3$ is odd, choose $j=p-1-a_0$ and $i_0=p^3j+D$.
	Then $j\le p-4$ is even and
	\[
		bj+ai_0\equiv(a+pb)p^3j+aD\equiv p^3D(j+a)\equiv0\pmod N.
	\]
	Hence $\#A_{\ell,0}=1$.
	Every even $j\le p-4$ has $\wt(j)\le e-2$.
	Hence $\wt(\ell)=2\wt(j)+4\le2e=m$.
	Since $\#A_{\ell,0}=1$, one has $\nu_2(C_{\ell,0})=\wt(\ell)$ by \cref{eq:C-ell-t-expansion}.
	If $F$ is maximal, then $S_F=k$ by \cref{thm:notcoprime-properh-k}.
	By \cref{thm:v2C}, $\nu_2(C_{\ell,0})\ge m+1$ since $\wt(\ell)=m$ and $q-1\nmid\ell$, a contradiction.
	Hence $F$ is not maximal.
\end{proof}

\subsection{The mask when minus one is not generated}

\begin{theorem}\label{thm:mask-no-minus-one}
	Suppose $F$ is maximal, $s=1$, and $1<h<q-1$.
	Let $e=\ord_R(2)$, and suppose $-1\notin\langle2\rangle\subseteq(\BZ/R\BZ)^*$.
	If $1\le\kappa\le q$ satisfies \cref{eq:full-mask-condition}, then $\kappa=1,q$, or $\kappa=2^{m/2}, q+1-2^{m/2}$ if $m$ is even and $R\mid2^{m/2}-1$.
\end{theorem}

\begin{proof}
	The complement symmetry allows us to assume $\kappa\le q/2$.
	Put $\theta=\kappa/(q+1)$ and retain the sequences $c_i,\delta_i,\varepsilon_i$ from its proof.
	The condition at $t=1$ gives $\kappa\equiv1\pmod R$.
	Since the residue $-1$ is not generated by two, every change of $\varepsilon_i$ occurs at a multiple of $e$, and at such an index
	\[
	\delta_{je}=\varepsilon_{je}-\varepsilon_{je-1}.
	\]
	Put $p=2^e$, $T=m/e$, and $E_j=\varepsilon_{je}$ for $0\le j\le T$.
	Thus $E_0=0$, $E_T=1$, and
	\begin{align*}
		c_{te}&
		=c_{te}-p^t c_0
		=\sum_{j=1}^{t} p^{t-j} (c_{je}-p c_{(j-1)e})
		=\sum_{j=1}^{t} p^{t-j} (E_j-E_{j-1})\\&
		=E_t+(p-1)\sum_{j=1}^{t-1} E_jp^{t-j-1}.
	\end{align*}
	In particular, $\kappa=c_m\le p^{T-1}$, $\theta<1/p$, $\lfloor p^T\theta\rfloor=\kappa-1$, and
	\[
		\theta=(p-1)\cdot (0.0E_1E_2\cdots E_T\cdots)_{(p)},
	\]
	where the subscript $(p)$ denotes the base-$p$ expansion.
	
	If $E_t=1$ and $E_{t+1}=0$, then $1\le t\le T-2$.
	Write $A=\lfloor p^t\theta\rfloor$ and $p^t\theta=A+S$.
	Since
	\[
		p^t\theta=(p-1)\cdot(E_1\cdots E_{t-1}.10E_{t+2} \cdots E_T\cdots)_{(p)},
	\]
	it follows that $A=(p-1)(E_1\cdots E_{t-1})_{(p)}$ and
	\[
		\frac{p-1}{p}\le S<\frac{p-1}{p}+\frac1{p^2}.
	\]
	Thus $c_{te}=E_t+(p-1)(E_1\cdots E_{t-1})_{(p)}=1+A$ and $c_{te+1}=\lfloor (2^{te+1}+1)\theta\rfloor
	=2A+\lfloor 2S+\theta\rfloor$.
	By hypotheses, $e\ge2$ and then $te+1$ is not an allowed change position.
	Thus $c_{te+1}=2c_{te}=2A+2$, which contradicts $2S+\theta<2$.
	Thus the sequence $E_0,\ldots,E_T$ never decreases, and it must be $0\cdots 01\cdots 1$.
	Therefore, $\kappa=c_m=1+(p-1)(E_1\dots E_{t-1})_{(p)}=p^\alpha=2^u$ for some $0\le u<m$.

	If $0<u<m/2$, then $\pi_\kappa(2^u+1)=2^{2u}+2^u-1$ and $2^u\XOR \pi_\kappa(2^u+1)=2^{2u}+2^{u+1}-1\equiv 2\pmod R$, impossible.
	If $u>m/2$, then $\pi_\kappa(2^{m-u}+1)=2^u-2$ and $2^{m-u}\XOR \pi_\kappa(2^{m-u}+1)=2^u-2^{m-u}-2\equiv -2\pmod R$, impossible.
	Therefore, $u=0$ or $u=m/2$.

	It remains to check sufficiency.
	Let $p_0=2^{m/2}$.
	Then $\gcd(p_0,q+1)=1$.
	Write $t=1+A+p_0B$ with $0\le A,B<p_0$, and put $z=A\XOR B$.
	Then $\pi_{p_0}(t)=p_0A+(p_0-1-B)$ and $(t-1)\XOR \pi_{p_0}(t)=(p_0-1)(z+1)$, which is divisible by $R$ for all $t$ if and only if $R\mid p_0-1$.
	The result then follows.
\end{proof}

\begin{corollary}
	\label[corollary]{cor:no-minus-one-complete}
	If $F$ is maximal, $s=1$, $1<h<q-1$, and $-1\notin\langle2\rangle\subseteq(\BZ/R\BZ)^*$, then $F$ is EA equivalent to $x^{q+1}$.
	In this case, $\ord_R(2)\ne m/2$.
\end{corollary}

\begin{proof}
	\cref{thm:mask-no-minus-one} gives possible masks: endpoints or half-block masks.
	Half-block masks are excluded by \cref{thm:half-block-complete-exclusion}.
	Endpoints are classified by \cref{thm:all-endpoint}, and then $\ord_R(2)\ne m/2$.
\end{proof}

\subsection{The mask when \texorpdfstring{$R>3$}{R>3}}

\begin{theorem}
	\label{thm:semiprimitive-mask-rigidity}
	Suppose $F$ is maximal, $s=1$, $1<h<q-1$, $e=\ord_R(2)\ge4$, and $2^{e/2}\equiv-1\pmod R$.
	If $1\le\kappa\le q$ satisfies \cref{eq:full-mask-condition}, then $\kappa=1,q$, or $\kappa=2^{m/2}, q+1-2^{m/2}$ if $m$ is even and $R\mid2^{m/2}-1$.
\end{theorem}

\begin{proof}
	Use notations in \cref{lem:first-carry} and assume $\kappa\le q/2$ by the complement symmetry.
	The endpoint $\kappa=1$ is immediate, so assume $\kappa>1$.
	Put
	\[
		f=e/2\ge2,\qquad p=2^f\ge4,\qquad T=m/f.
	\]
	Since $e\mid m$, $T$ is even. A change of the binary state $\varepsilon_i$ is possible only if $2^i\equiv\pm1\pmod R$, which here means $f\mid i$.
	Write
	\[
		C_i=c_{if},\quad E_i=\varepsilon_{if},\quad \Delta_i=C_i-pC_{i-1}\quad(1\le i\le T).
	\]
	Then
	\begin{equation}
		\label{eq:semiprimitive-carry}
		\Delta_i=(-1)^i(E_i-E_{i-1}),\qquad
		E_0=0,\ E_T=1,\ C_0=0,\ C_T=\kappa.
	\end{equation}
	Indeed, $\Delta_i\equiv(-1)^i(E_i-E_{i-1})\pmod R$ and both sides lie in $\{-1,0,1\}$.
	The first change is an upward change at an even index by \cref{lem:first-carry}, in particular $\Delta_1=0$.
	Expanding the recurrence and using $\Delta_i\le1$ gives
	\[
		\kappa=\sum_{i=1}^T\Delta_i p^{T-i}
		\le\frac{p^{T-1}-1}{p-1},\qquad \theta<\frac1{p(p-1)}.
	\]

	We first prove that no $\Delta_i$ is negative.
	If $\Delta_{i+1}=-1$, write $r=T-i\ge1$ and
	\[
		D_0=\kappa-p^r C_i
		=\sum_{l=i+1}^T\Delta_l p^{T-l}
		\le-\frac{(p-2)p^{r-1}+1}{p-1}.
	\]
	Because $p^T\theta=\kappa-\theta$, this gives
	\[
		p^i\theta-C_i
		=\frac{D_0-\theta}{p^r}
		<-\frac{p-2}{p(p-1)}<-\theta.
	\]
	This contradicts $C_i=\lfloor p^i\theta+\theta\rfloor$.
	Thus all $\Delta_i\in\{0,1\}$.

	Consequently, $\kappa$ has a sparse base-$p$ expansion
	\[
		\kappa=\sum_{v\in\CS}p^v.
	\]
	The set $\CS$ has odd cardinality and its elements, in decreasing order, alternate in parity, beginning and ending with even exponents.
	Write
	\[
		M_0=\max\CS,\qquad g=T-M_0\ge2, \qquad l=\min\CS.
	\]
	Both $g$ and $l$ are even.
	The recurrence identifies the prefixes of $\kappa$ exactly
	\[
		A_i:=C_i=\left\lfloor\frac{\kappa}{p^{T-i}}\right\rfloor,
		\qquad A_i<p^{i-1}\quad(1\le i<T).
	\]
	When nonzero, the leading base-$p$ exponent of $A_i$ is $i-g$.
	Also $c_{if+1}=2A_i$ for $i<T$, because $f\ge2$.

	We need a consequence of the actual-bit condition that is stronger than the residue recurrence.
	For every $i\in\CS$ with $i>l$, put
	\[
		V_i=(\kappa\bmod p^i)-1.
	\]
	The base-$p$ digit of $\kappa-1$ at position $i$ is one.
	At binary position $if+1$, subtraction of $2A_i<p^i$ leaves this digit either zero or one, so that binary bit is zero.
	\cref{eq:actual-mask-bit} gives
	\begin{equation}
		\label{eq:semiprimitive-occupied-bit}
		E_i=1-(\kappa\bmod2),\qquad V_i<A_i.
	\end{equation}
	The second assertion follows by applying the same formula at $if$:
	the low bit of the digit initially equal to one must become zero,
	which occurs precisely when the lower part borrows, namely $V_i<A_i$.

	Suppose $i>w>0$ are consecutive occupied exponents. Then $V_i\ge p^w-1$, while the sparse prefix has $A_i<p^{i-g+1}/(p-1)$.
	These inequalities imply $w\le i-g$.
	As consecutive occupied exponents have opposite parity and $g$ is even, we obtain the gap bound $i-w\ge g+1$.

	Assume first that $\kappa$ is even.
	Its first positive carry occurs at binary index $gf$.
	\cref{lem:first-carry} therefore forces $l=g$.
	If $\#\CS=1$, then $M_0=g$, $T=2g$, and $\kappa=p^{T/2}=\sqrt q$, as required.
	Otherwise, $\#\CS\ge3$.
	The gap between the two largest occupied exponents is at least $g+1$, so the second state change occurs after index $2g$.
	Hence $E_{2g}=1$, and $A_{2g}=p^g$.
	The gap between the two smallest occupied exponents is also at least $g+1$.
	Therefore the digit of $\kappa-1$ at position $2g$ is zero,	and its lower part is exactly $p^g-1$.
	Subtracting $A_{2g}=p^g$ borrows into that digit, making its low bit one.
	Since $\kappa$ is even, \cref{eq:actual-mask-bit} gives $E_{2g}=0$, a contradiction.

	Assume next that $\kappa$ is odd.
	Then $l=0$.
	If $\#\CS=1$, we have $\kappa=1$.
	Otherwise let $s$ be its smallest positive exponent, which is odd.
	\cref{lem:first-carry} implies $s>g$.
	For $g\le i<s$, the digit of $\kappa-1$ at $i$ and all its lower digits are zero, whereas $A_i>0$.
	The resulting borrow and \cref{eq:actual-mask-bit} give $E_i=1$.
	At $i=s$, \cref{eq:semiprimitive-occupied-bit} gives $E_s=0$.
	Thus the second state change is exactly at $s$, and the second largest occupied exponent is $T-s$.

	Let $t$ be the next occupied exponent above $s$.
	Since $i-w\ge g+1$, $t-s\ge g+1$.
	Put $J=s+g<t<T$.
	The digits of $\kappa-1$ at $J-1$ and $J$ are zero, and their lower parts both equal $p^s$.
	The two largest occupied exponents give
	\[
		A_J\ge p^s+p^g>p^s,
		\qquad A_{J-1}<p^s.
	\]
	Hence subtraction borrows at $J$ but not at $J-1$.
	As $\kappa$ is odd, \cref{eq:actual-mask-bit} gives $E_{J-1}=0$, $E_J=1$.
	But $J=s+g$ is odd.
	This upward change would require $\Delta_J=-1$ in \cref{eq:semiprimitive-carry}, already excluded.
	This contradiction eliminates the odd case with more than one term.

	Undoing complement symmetry leaves only the stated endpoints and half-block multipliers.
	The divisibility $R\mid\sqrt q-1$ for a half-block follows from the condition at $t=1$.
	Sufficiency of the listed multipliers was checked in \cref{thm:mask-no-minus-one}.
\end{proof}

\begin{corollary}
	\label{cor:only-R-three}
	If $F$ is maximal, $s=1$, $1<h<q-1$, and $R\ne3$, then $F$ is EA equivalent to $x^{q+1}$.
\end{corollary}

\begin{proof}
	If $-1\notin\langle2\rangle\pmod R$, use \cref{cor:no-minus-one-complete}.
	Otherwise $e=\ord_R(2)$ is even.
	If $e\ge4$, \cref{thm:semiprimitive-mask-rigidity} leaves only endpoints and half-blocks, and \cref{thm:half-block-complete-exclusion} excludes the latter.
	The endpoint classification \cref{thm:all-endpoint} then applies.
	The only alternative is $e=2$, which implies $R\mid2^2-1=3$.
	Since $R>1$, this is exactly $R=3$.
\end{proof}

\subsection{The mask when \texorpdfstring{$R=3$}{R=3}}

\begin{lemma}
	\label[lemma]{lem:R3-small-theta}
	Suppose $F$ is maximal, $s=1$, $h=(q-1)/3$, and $m\ge6$ is even.
	Suppose $\kappa$ satisfies \cref{eq:full-mask-condition}.
	Normalize $1\le\kappa\le q/2$ and use notations in \cref{lem:first-carry}, then $\theta<1/4$ and $\delta_i\in\{0,1\}$ for $1\le i\le m$.
\end{lemma}

\begin{proof}
	The condition at $t=1$ gives $\kappa\equiv1\pmod3$.
	The singleton conditions and \cref{lem:first-carry}
	give
	\begin{equation}\label{eq:R3-state-system}
		\begin{gathered}
			c_i\equiv(-1)^i\varepsilon_i\pmod3,\qquad \delta_i=(-1)^i(\varepsilon_i-\varepsilon_{i-1}),\\
			\varepsilon_i\in\{0,1\},\qquad \varepsilon_0=0,\quad\varepsilon_m=1,\\
			\varepsilon_i\equiv1+\kappa+[\kappa-1-c_i]_i\pmod2
			\quad(0\le i<m).
		\end{gathered}
	\end{equation}
	Here $c_0=0$ and $c_m=\kappa$.
	The exact reverse-bit form, proved above, is
	\begin{equation}\label{eq:R3-reverse-bit}
		\varepsilon_i\equiv1+\kappa+
		\lfloor(2^{m-i}-1)\theta\rfloor\pmod2.
	\end{equation}
	We also use the identity
	\begin{equation}\label{eq:R3-reverse-floor}
		c_{m-k}=\Bigl\lfloor\frac{\kappa}{2^k}+(1-2^{-k})\theta\Bigr\rfloor.
	\end{equation}

	Write $\kappa=4t+r$, $0\le r<4$.
	Since $\theta<1/2$, \cref{eq:R3-reverse-floor} gives $c_{m-2}=t+\eta$, and
	\[
		\eta=1\ \Longleftrightarrow\ r=3\text{ and }\theta>\frac13.
	\]
	The equality $\theta=1/3$ is impossible since $q+1\equiv2\pmod3$.
	Moreover $t\equiv1-r\pmod3$ and, by \cref{eq:R3-reverse-bit}, $\varepsilon_{m-2}\equiv1+r+\lfloor3\theta\rfloor\pmod2$.
	If $\theta>1/3$, the respective lists of residues $c_{m-2}\bmod3$ and values $\varepsilon_{m-2}$, as $r$ ranges from zero to three, are $(1,0,2,2)$ and $(0,1,0,1)$.
	No entry agrees, contrary to \cref{eq:R3-state-system}.
	If $\theta<1/3$, agreement is possible only for $r=0,1$.
	Therefore
	\begin{equation}\label{eq:R3-initial-bound}
		\theta<\frac 13,\qquad \kappa\equiv0\text{ or }1\pmod4.
	\end{equation}

	Suppose $\theta>1/4$.
	Then $c_1=0$, $c_2=1$, $c_3=2$, so $\varepsilon_2=\varepsilon_3=1$.
	At the even index four a state initially equal to one allows $\delta_4$ only to be zero or minus one. Since $c_4=\lfloor17\theta\rfloor\ge4$, it follows that
	\begin{equation}\label{eq:R3-c4}
		c_4=4,\quad\varepsilon_4=1,\quad\theta<\frac{5}{17}.
	\end{equation}

	If $\kappa$ is even, \cref{lem:first-carry} gives $v_2(\kappa)=2$.
	The actual bits in \cref{eq:R3-state-system}, first at $i=3$ and then at $i=4$, give $\kappa\equiv4\pmod{16}$ and $\kappa\equiv20\pmod{32}$.
	For $k=2,3,4,5$, the fractional parts on the right of \cref{eq:R3-reverse-floor} are respectively
	\[
		0+\frac34\theta,\quad \frac48+\frac78\theta,\quad \frac4{16}+\frac{15}{16}\theta,\quad \frac{20}{32}+\frac{31}{32}\theta.
	\]
	All are less than one by $\theta<1/3$.
	Thus $c_{m-k}=\lfloor\kappa/2^k\rfloor$ for these four indices.
	The low bits of $20$ now give $\delta_{m-4}=1$, $\delta_{m-3}=0$, and $\delta_{m-2}=1$.
	The two nonzero increments occur at even indices, and therefore both require a change from zero to one in~\cref{eq:R3-state-system}.
	The intervening zero increment leaves the state unchanged.
	This is impossible.
	These indices are valid also when $m=6$.

	It remains to exclude odd $\kappa$ under $\theta>1/4$.
	\cref{lem:first-carry} gives $\kappa\equiv1\pmod8$.
	Write $\kappa=8t+1$.
	\cref{eq:R3-reverse-floor} gives $c_{m-3}=t$, and $\kappa\equiv1\pmod3$ gives $t\equiv0\pmod3$.
	Hence $\varepsilon_{m-3}=0$.
	By \cref{eq:R3-reverse-bit}, $\lfloor7\theta\rfloor$ is even, so $\theta\ge2/7$.
	Equality would force $q+1=7$, since $\gcd(\kappa,q+1)=1$,
	which is impossible for $m\ge6$.
	Consequently $2/7<\theta<5/17$.
	The actual bits at $i=3,4$ give $\kappa\equiv1\pmod{32}$.
	When $m=6$, normalization $\kappa\le32$ forces $\kappa=1$,
	a contradiction. We may therefore assume $m\ge8$.

	Now $c_5=9$, so $\delta_5=1$, $\varepsilon_5=0$.
	Its actual bit forces $\kappa\equiv33\pmod{64}$.
	Next $c_6$ is either $18$ or $19$.
	If $c_6=19$, its state is one and its actual bit gives $\kappa\equiv97\pmod{128}$.
	\cref{eq:R3-reverse-floor} then yields
	\[
		c_{m-7}=\Bigl\lfloor\frac{\kappa}{128}\Bigr\rfloor+1,\quad
		c_{m-6}=\Bigl\lfloor\frac{\kappa}{64}\Bigr\rfloor,\quad
		c_{m-5}=\Bigl\lfloor\frac{\kappa}{32}\Bigr\rfloor.
	\]
	For the first equality the relevant fractional part is $(97+127\theta)/128$, which lies strictly between one and two;
	for the other two it is less than one.
	It follows that $\delta_{m-6}=-1$ and $\delta_{m-5}=1$.
	An even negative increment and an odd positive increment both requirea change from one to zero, and cannot occur consecutively.
	This excludes $c_6=19$.

	Therefore
	\[
		c_6=18,\quad \varepsilon_6=0,\quad \theta<19/65,\quad\kappa\equiv33\pmod{128}.
	\]
	The next carry $c_7$ is $36$ or $37$.
	An odd positive increment cannot start from state zero, so $c_7=36$ and $\varepsilon_7=0$.
	Thus $\theta<37/129$, and its actual bit gives $\kappa\equiv161\pmod{256}$.
	For $m=8$, this contradicts $\kappa\le128$.
	For $m\ge10$, apply \cref{eq:R3-reverse-floor} with $k=5,6,7,8$.
	The relevant residues of $\kappa$ are $1,33,33,161$, respectively; each fractional part is less than one using $\theta<37/129$.
	Thus all four carries are ordinary binary prefixes, and $\delta_{m-7}=1$, $\delta_{m-6}=0$, $\delta_{m-5}=1$.
	The two nonzero increments now occur at odd indices and require two changes from one to zero with no intervening change.
	This is again impossible.
	We have excluded $\theta>1/4$ in both parity cases.
	Equality $\theta=1/4$ is impossible because $q+1$ is odd.
	Hence $\theta<1/4$.

	Finally suppose $\delta_j=-1$.
	\cref{eq:R3-state-system} implies $\delta_{j+1}\ne1$.
	Indeed, at either parity such an increment would repeat the same state change immediately.
	Also $\delta_m\ne-1$, since $m$ is even and $\varepsilon_m=1$, so $j<m$.
	Expanding the recurrence and using $\delta_i\le1$ gives
	\[
		\kappa-2^{m-j+1}c_{j-1}
		=\sum_{i=j}^m2^{m-i}\delta_i
		\le-2^{m-j}+\sum_{i=j+2}^m2^{m-i}
		=-2^{m-j-1}-1.
	\]
	Since $2^m\theta=\kappa-\theta$, this implies $2^{j-1}\theta-c_{j-1}<-1/4$.
	But the defining floor gives $2^{j-1}\theta-c_{j-1}\ge-\theta>-1/4$.
	The contradiction excludes every negative increment.
\end{proof}

\begin{theorem}\label{thm:R3-mask-complete}
	Suppose $F$ is maximal, $s=1$, $h=(q-1)/3$, and $m\ge6$ is even.
	If $1\le\kappa\le q$ satisfies \cref{eq:full-mask-condition}, then $\kappa=1$ or $q$, or $2^{m/2},q+1-2^{m/2}$ if $4\mid m$.
\end{theorem}

\begin{proof}
	Normalize $\kappa\le q/2$ and retain the preceding notation.
	For arbitrary $t$, define
	\[
		C(t)=\lfloor\theta t\rfloor,\qquad y=\pi_\kappa(t).
	\]
	The exact formula and its residue are
	\begin{equation}\label{eq:R3-full-input}
		y=\kappa t-1-(q+1)C(t),\qquad y\equiv t-1+C(t)\pmod3.
	\end{equation}
	The second equality uses $\kappa\equiv1\pmod3$, obtained at $t=1$.

	Assume $\kappa>1$ and let $u$ be the first index with $c_u>0$.
	By \cref{lem:first-carry}, $u$ is even, $c_u=1$, and
	\[
		\kappa\text{ even}\Rightarrow v_2(\kappa)=u,\qquad \kappa\text{ odd}\Rightarrow v_2(\kappa-1)>u.
	\]
	Also $u<m$, since $c_{m-1}=\lfloor\kappa/2+\theta/2\rfloor\ge1$ for $\kappa>1$.
	\cref{lem:R3-small-theta} gives positive binary prefixes:
	\begin{equation}\label{eq:R3-positive-prefixes}
		\kappa=\sum_{i=1}^m2^{m-i}\delta_i,\qquad A_i:=c_i=\left\lfloor\frac{\kappa}{2^{m-i}}\right\rfloor.
	\end{equation}
	The nonzero increments occur at positions of alternating parities, beginning and ending with even positions.
	Their number is odd, since the state starts at zero and ends at one.
	Thus the occupied bit positions of $\kappa$ also alternate in parity, with both extreme positions even.
	Its highest bit is $M=m-u$.

	We first exclude every odd $\kappa>1$.
	Put $s=v_2(\kappa-1)>u$.
	Since $\kappa\ge2^{M}+1$, one has $\theta>2^{-u}$.
	Consider the half-open interval $I=[\theta^{-1},2\theta^{-1})$.
	Since its length is $\theta^{-1}>4$, it contains an integer $t\equiv3\pmod4$.
	Furthermore $1\le t-1<2^s$ and $C(t)=1$, because its lower endpoint exceeds three, and $2/\theta<2^{u+1}\le2^s$.
	As $\kappa\equiv1\pmod{2^s}$ and $2^s\mid q$, \cref{eq:R3-full-input} gives $y\bmod2^s=t-2$.
	The input $t-1$ has no bits above this block and $(t-1)\XOR (t-2)=3$ since $v_2(t-1)=1$.
	Hence
	\[
		(t-1)\XOR y=3+y-(t-2)
		\equiv3+t-(t-1)+1\equiv2\pmod3.
	\]
	This contradiction proves that the only odd normalized multiplier is $\kappa=1$.

	Now suppose $\kappa$ is even.
	Its lowest occupied bit is $u$.
	We first obtain a stronger bound on $\theta$ from a nonsingleton input.
	Take
	\[
		t=2^u-1,\qquad C(t)=\lfloor(2^u-1)\theta\rfloor.
	\]
	Since $c_u=1$, this carry is zero or one.
	If it is one, divisibility $2^u\mid\kappa$ gives $y\bmod2^u=t-1$.
	Thus the low bits agree, and $(t-1)\XOR y=y-(t-1)\equiv1\pmod3$ by \cref{eq:R3-full-input}.
	This is impossible.
	Consequently
	\begin{equation}\label{eq:R3-strong-bound}
		\theta<\frac1{2^u-1}.
	\end{equation}

	If $\kappa$ has only one occupied bit, its highest and lowest positions are equal, so $M=u$, $m=2u$, and $\kappa=2^{m/2}$.
	Since $u$ is even, this alternative requires $4\mid m$.
	Suppose instead that there is more than one occupied bit.
	Their number is odd, hence at least three.
	Therefore $M\ge u+2$ and $m\ge2u+2$.
	All indices through $2u$ used below are strictly less than $m$.

	Let $H$ be the second highest occupied bit, and put $g=M-H$.
	The support alternates in parity, so $g$ is odd.
	If $g\le u-1$, then $\kappa\ge2^M+2^{M-u+1}$, whereas
	\[
		(2^M+2^{M-u+1})(2^u-1)-(2^{M+u}+1)
		=2^{M-u+1}(2^{u-1}-1)-1>0.
	\]
	This contradicts \cref{eq:R3-strong-bound} since $M+u=m$.
	Thus $g\ge u+1$, and the second state change occurs after $2u$.
	It follows that
	\begin{equation}\label{eq:R3-isolated-top}
		A_i=2^{i-u},\qquad\varepsilon_i=1
		\quad(u\le i\le2u).
	\end{equation}

	For clarity, write $d_i=[\kappa]_i$ and $B_i=\kappa\bmod2^i$.
	Since $0\le A_i<2^i$, the actual-bit condition becomes
	\begin{equation}\label{eq:R3-borrow-bit}
		\varepsilon_i\equiv 1+d_i+\ind_{\{B_i\le A_i\}}\pmod2
		\quad(\kappa\text{ even}).
	\end{equation}
	Indeed, subtracting $A_i+1$ from $\kappa$ changes its $i$-th bit precisely when its lower part $B_i$ is smaller than $A_i+1$; the non-strict inequality in \cref{eq:R3-borrow-bit} is essential.
	For $u<i<2u$, one has $B_i\ge2^u>A_i$, so \cref{eq:R3-isolated-top,eq:R3-borrow-bit} give $d_i=0$.
	Therefore $B_{2u}=2^u=A_{2u}$.
	At $i=2u$, the same equations now force $d_{2u}=1$.
	The lowest two occupied bit positions would be $u$ and $2u$, both even, contradicting the alternating parity of the support.
	No even multiplier with multiple occupied bits is possible.

	This proves necessity after restoring complement symmetry.
	For sufficiency, the endpoints give XOR equal to zero or $q-1$.
	For the half-block, put $p=2^{m/2}$ and write $t-1=pA+B$, $0\le A,B<p$.
	Direct reduction modulo $p^2+1$ gives $\pi_p(t)=pB+(p-1-A)$.
	Writing $T=A\XOR B$, one obtains
	\[
		\pi_p(t)\XOR (t-1)=pT+(p-1-T)=(p-1)(T+1).
	\]
	This is divisible by three when $4\mid m$.
	Also $\gcd(p,p^2+1)=1$.
	Complement symmetry supplies the other half-block multiplier.
	The list is therefore exact.
\end{proof}

\begin{corollary}
	\label{cor:R3-no-maximal}
	If $s=1$, $h=(q-1)/3$, and $m\ge6$ is even, then $F$ is not maximal.
\end{corollary}

\begin{proof}
	\cref{pro:coprime-properh-coefH-XOR,thm:R3-mask-complete} leave only endpoints and half-blocks.
	The half-block alternatives are excluded by \cref{thm:half-block-complete-exclusion}.
	An endpoint would require $\ord_R(2)=m$ by \cref{thm:all-endpoint}.
	Here $R=3$ has order two, contrary to $m\ge6$.
\end{proof}

\subsection{Completion of the classification}

\begin{theorem}
	\label{thm:all-nonendpoint}
	If $F$ is maximal, $s=1$, and $1<h<q-1$, then $F$ is EA equivalent to $x^{q+1}$.
\end{theorem}

\begin{proof}
	\cref{cor:only-R-three} classifies every proper case with $R\ne3$.
	\cref{cor:R3-no-maximal} excludes $R=3$ for even $m\ge6$. For $m=2$, the proper case is empty. For $m=4$, we have $q=16$, $N=255$, and the proper coprime branch requires $s=1$ and $1<h<15$. The divisors of $q-1=15$ give $h\in\{3,5\}$.
	
	If $h=3$, then $R=5$ and $e=\operatorname{ord}_5(2)=4=m$. \cref{pro:full-R-endpoint} forces $j=0$ or $q-1$, so the endpoint case applies, and \cref{thm:all-endpoint} yields EA equivalence to $x^{q+1}$.
	
	If $h=5$, then $R=3$ and $e=\operatorname{ord}_3(2)=2$, $p=4$, and $R=3\mid p-1$, so \cref{thm:half-block-complete-exclusion} applies directly to show that $F$ is not maximal.
\end{proof}

\section*{Acknowledgment}

X. Xie is partially supported by NSFC (Grant No. 62402004).
Y. Ouyang is partially supported by NSFC (Grant No. 12371013) and QNMP (Grant No. 2021ZD0302902).
S. Zhang is partially supported by State Key Laboratory of Cyberspace Security Defense (Grant No. 2025-MS-04).

\subsection*{Declaration of AI use}

The authors used \textsf{ChatGPT} and \textsf{Workbuddy} to assist in developing mathematical arguments and derivations presented in this paper. All AI-assisted mathematical results and proofs have been independently verified by the authors, who take full responsibility for the accuracy and integrity of the paper.


\begin{thebibliography}{HWW+23}
	\bibitem[AKM+22]{AnbarKalayciMeidlMerai2020}
	N. Anbar, T. Kalayc{\i}, W. Meidl, L. M{\'e}rai,
	On a class of functions with the maximal number of bent components,
	\emph{IEEE Transactions on Information Theory} \textbf{68}(9) (2022), 6174--6186.

	\bibitem[Car21]{Carlet2021}
	C. Carlet,
	\emph{Boolean Functions for Cryptography and Coding Theory},
	Cambridge University Press, 2021.

	\bibitem[Flo16]{Flori2016}
	J.-P. Flori,
	\emph{A conjecture about Gauss sums and bentness of binomial Boolean functions},
	In: Duquesne, S., Petkova-Nikova, S. (eds) Arithmetic of Finite Fields. WAIFI 2016. Lecture Notes in Computer Science, vol. 10064 Springer Cham, 2016, 143--159.

	\bibitem[GMM11]{GologluMcGuireMoloney2011}
	F. Gologlu, G. McGuire, R. Moloney,
	Binary Kloosterman sums using Stickelberger's theorem and the Gross--Koblitz formula,
	\emph{Acta Arithmetica} 148 (2011), 269--279.

	\bibitem[HKM12]{HellesethKholoshaMesnager2012}
	T. Helleseth, A. Kholosha, S. Mesnager,
	\emph{Niho bent functions and Subiaco hyperovals},
	in Theory and Applications of Finite Fields, ser. Contemporary Mathematics, M. Lavrauw, G. L. Mullen, S. Nikova, D. Panario, and L. Storme, Eds., vol. 579. Providence, Rhode Island: American Mathematical Society, 2012, 91--101.

	\bibitem[HWW+23]{HuWangXieLuo2021}
	H. Hu, B. Wang, X. Xie, Y. Luo,
	An open problem about monomial bent functions,
	\emph{IEEE Transactions on Information Theory} \textbf{69}(12) (2023), 8111--8115.

	\bibitem[MS77]{MacWilliamsSloane1977}
	F. J. MacWilliams, N. J. A. Sloane,
	\emph{The Theory of Error-Correcting Codes}, North-Holland, 1977.

	\bibitem[MZT+19]{MesnagerZhangTangZhou2018}
	S. Mesnager, F. Zhang, C. Tang, Y. Zhou,
	Further study on the maximum number of bent components of vectorial functions,
	\emph{Designs, Codes and Cryptography} {\bf 87} (2019), 2597--2610.

	\bibitem[PPM+18]{PottPasalicMuratovicBajric2018}
	A. Pott, E. Pasalic, A. Muratovic-Ribic, S. Bajric,
	On the maximum number of bent components of vectorial functions,
	\emph{IEEE Transactions on Information Theory} \textbf{64}(1) (2018), 403--411.

	\bibitem[XOH25]{XieOuyang2023}
	X. Xie, Y. Ouyang, H. Hu,
	On vectorial functions with maximal number of bent components,
	\emph{Designs, Codes and Cryptography} {\bf 93} (2025), 1889--1910.

	\bibitem[XOZ26]{XieOuyang2026}
	X. Xie, Y. Ouyang, S. Zhang,
	On quadratic binomial vectorial functions with maximal bent components,
	\emph{arXiv: 2604.08311} (2026).

\end{thebibliography}
\end{document}